\ifdefined\pdfoutput\pdfoutput=1\fi
\PassOptionsToPackage{unicode}{hyperref}
\PassOptionsToPackage{hyphens}{url}
\PassOptionsToPackage{dvipsnames,svgnames,x11names}{xcolor}
\documentclass[
  11pt,
  a4paper,
]{article}
\usepackage{amsmath,amssymb}
\usepackage[T1]{fontenc}
\usepackage[utf8]{inputenc}
\usepackage{textcomp} 
\usepackage{mathrsfs} 
\usepackage{lmodern}
\IfFileExists{upquote.sty}{\usepackage{upquote}}{}
\IfFileExists{microtype.sty}{
  \usepackage[]{microtype}
  \UseMicrotypeSet[protrusion]{basicmath} 
}{}
\makeatletter
\@ifundefined{KOMAClassName}{
  \IfFileExists{parskip.sty}{%
    \usepackage{parskip}
  }{
    \setlength{\parindent}{0pt}
    \setlength{\parskip}{6pt plus 2pt minus 1pt}}
}{
  \KOMAoptions{parskip=half}}
\makeatother
\usepackage{xcolor}
\usepackage[margin=20mm]{geometry}
\usepackage{longtable,booktabs,array}
\usepackage{calc} 
\usepackage{etoolbox}
\makeatletter
\patchcmd\longtable{\par}{\if@noskipsec\mbox{}\fi\par}{}{}
\makeatother
\IfFileExists{footnotehyper.sty}{\usepackage{footnotehyper}}{\usepackage{footnote}}
\makesavenoteenv{longtable}
\usepackage{microtype}
    \usepackage{fvextra}
    \DefineVerbatimEnvironment{Highlighting}{Verbatim}{breaklines,commandchars=\\\{\},fontsize=\small}
\usepackage{bookmark}
\IfFileExists{xurl.sty}{\usepackage{xurl}}{} 
\hypersetup{
  pdftitle={From Prime Sums to Gram Determinants: Worked Examples in a Theta-Lift Approach to Dirichlet GRH},
  pdfauthor={Michel Planat},
  colorlinks=true,
  linkcolor={Maroon},
  filecolor={Maroon},
  citecolor={Blue},
  urlcolor={Blue},
  pdfcreator={LaTeX via pandoc}}

\title{From Prime Sums to Gram Determinants: Worked Examples in a
Theta-Lift Approach to Dirichlet GRH}
\author{Michel Planat}
\date{2 December 2026}

\begin{document}
\begin{center}{\Large\bfseries From Prime Sums to Gram Determinants: Worked Examples in a Theta-Lift Approach to Dirichlet GRH\par}\medskip Michel Planat\par\small Institut FEMTO-ST, CNRS UMR 6174\par Université Marie et Louis Pasteur, Besançon, France\par 2 December 2026\par\small Correspondence: \href{mailto:michel.planat@femto-st.fr}{michel.planat@femto-st.fr}\end{center}\vspace{1em}

\begin{abstract}
We explain the size-versus-divisibility mechanism in a theta-lift approach to Dirichlet GRH through a comparison of characters of conductors 3, 4, 5 and 8. The worked examples distinguish prime-power counts, derivative budgets, residue restrictions and place-dependent thresholds. Five explicit obstructions collect the consequences of conflating these roles. The ramp is introduced as the gain left after paying the cheaper of two coupling costs; the appendix L-values make the centering constant concrete before its CM-period normalization. We retain the gain identity, rational-normalization lemma and conditional determinant estimate, together with rank-two examples of denominator correction and determinant cancellation. A conditional implication lists the construction and analytic inputs still needed for the zero theorem. The actual theta construction, its determinant lower bound and the analytic pole-exclusion criterion remain attributed inputs. Exact-arithmetic checkers accompany all finite examples.
\end{abstract}


\section{Introduction}\label{introduction}

A prime-power count and a Gram determinant appear to measure different
objects. In the theta-lift approach discussed here, local divisibility
produces a prime sum, an archimedean norm supplies the competing size
bound, and an arithmetic determinant estimate compares both with the
same main term. This note explains that accounting through explicit
characters, finite kernels and rational matrices.

The route through the argument can be stated in human terms. First
count selected prime powers and smooth their staircase. A derivative
budget then meets a threshold at a partner place: only the excess
survives. Repeated theta lifts are required to turn this excess into
divisibility, while a Gaussian norm and a fixed period set the size
budget. Short integral forms and a lower determinant comparison must
refer to the same family. Their common main term can then be removed,
leaving a one-sided prime-remainder bound. A separate analytic
criterion is required to turn that bound into a statement about zeros.
The actual theta construction and the analytic criterion remain
attributed inputs.

The gain identity and normalization follow Adriazola's reconstruction
{[}1{]}, especially Sections 9.3--9.4 and Theorem 12.1. Rubinstein's
outline {[}2{]} explains the Frobenius partners, the ramp cost, the
Gaussian norm, the CM period and the determinant lower bound. Eto's
introduction {[}3{]} supplies the formal-group model and a projection
example. The formal-source reference is the readable grh edition at
revision \path{72fead102f663d5c7a407964a13dc0cf9d977207} {[}4{]}.
Claims about that development's verification are not independently
certified here. The present exposition makes no new unconditional RH
claim. A mechanism-level comparison with Stepanov {[}5{]} appears in
Section 6.

The teaching method is comparative. The conductors 3, 4, 5 and 8
separate features that one example can hide: an even conductor can
carry an odd character; the quadratic field can be real or imaginary;
the ramified prime can be 2, 3 or 5; every ramified power contributes,
whereas only odd inert powers do. The complete examples in Appendices
A--C are therefore part of the central explanation. Appendix C is a
controlled comparison: it holds the conductor, ramified prime,
budgets, partner convention and label weights fixed while changing
only the prime character.

\begin{center}
\small
\begin{tabular}{@{}lcccll@{}}
\toprule
Character & Conductor & Parity & Quadratic field & Ramified prime & Inert classes\\
\midrule
\(\chi_3\)&3&odd&\(\mathbb Q(\sqrt{-3})\)&3&\(2\pmod3\)\\
\(\chi_4\)&4&odd&\(\mathbb Q(i)\)&2&\(3\pmod4\)\\
\(\chi_5\)&5&even&\(\mathbb Q(\sqrt5)\)&5&\(2,3\pmod5\)\\
\(\chi_+\)&8&even&\(\mathbb Q(\sqrt2)\)&2&\(3,5\pmod8\)\\
\(\chi_-\)&8&odd&\(\mathbb Q(\sqrt{-2})\)&2&\(5,7\pmod8\)\\
\bottomrule
\end{tabular}
\end{center}

The comparison also exposes choices that change the problem.
\hyperref[comparison-proposition]{Proposition S} collects five explicit
obstructions to conflating the character conductor, the optional
residue modulus, the place labels, the quadratic field and the label
weight character. The appendices give the full computations behind
those obstructions. Their classical L-values and CM curves are worked
illustrations; the purpose is to show exactly which arithmetic role
each object serves.

For a first reading, Sections 1.1--1.5 and the prime-counting and
kernel calculations in the appendices provide the elementary route.
Section 1.6 leads with the two-cost explanation of the ramp, and
Section 1.7 uses the appendix L-values to make the centering constant
explicit before giving its period normalization. Their technical
remarks explain where algebraic number fields and local valuations
enter. Sections 2--5 then retain the gain identity, rational
normalization and conditional determinant argument in that order;
Section 6 explains multiplicity and the remaining analytic link.
Sections 7--9 delimit the claims, display the five inputs of the
\hyperref[conditional-route]{conditional implication to Dirichlet GRH},
and record reproducibility. The symbol table in Section 1.10 remains
available for reference.

\section{1 From characters to budgets and
cutoffs}\label{from-characters-to-budgets-and-cutoffs}

\subsection{1.1 A character and a place weight have different
jobs}\label{a-character-and-a-place-weight-have-different-jobs}

A Dirichlet character is a multiplicative function on the invertible
residue classes, extended by zero to nonunits. Its nonzero values are
roots of unity. The simplest nontrivial example we will use is the
quadratic character modulo 3:

\[
\begin{gathered}
\chi_3(n)=
\begin{cases}
0,&n\equiv0\pmod3,\\
1,&n\equiv1\pmod3,\\
-1,&n\equiv2\pmod3.
\end{cases}
\end{gathered}
\]

The source's quadratic character \(\chi_d\) acts on the integer n in the
prime sum. The positive integer \(\kappa(\tau)\) instead assigns an
order budget or threshold to a place \(\tau\). In general \(\kappa\) is
not multiplicative and is not a Dirichlet character. A positive weight
profile can nevertheless be expressed using characters of the place
group; our two-place example below does exactly this.

The initial teaching model has prime-character modulus 3 and place-label modulus 4; Appendix A uses prime-character modulus 4 and a separate place-label modulus 5. Appendix B treats the even quadratic character modulo 5 using an abstract label group, and Appendix C compares the primitive quadratic characters of discriminants +8 and -8. These small data do not satisfy the full admissibility conditions of the theta construction. Their purpose is to make the arithmetic kernels explicit.

\subsection{1.2 What the modified von Mangoldt function
counts}\label{what-the-modified-von-mangoldt-function-counts}

The von Mangoldt function \(\Lambda(n)\) equals log p when n is a
positive power of a prime p, and is zero otherwise. Define

\[
\begin{gathered}
\lambda_d(n)=\Lambda(n)(1-\chi_d(n)),\qquad
\lambda_{d,q}(n)=\mathbf1_{n\equiv1\pmod q}\lambda_d(n).
\end{gathered}
\]

The optional residue modulus q is coprime to d, as in the source; q = 1
means no residue-class restriction.

For a quadratic character, the factor \(1-\chi_d\) gives weight two at
odd powers of inert primes, zero at split prime powers and even powers
of inert primes, and weight one at powers of the ramified prime. This is
a weighted count of prime powers.

For \(\chi_3\), some first values are:

\begin{longtable}[]{@{}llrl@{}}
\toprule\noalign{}
n & \(\Lambda(n)\) & \(\chi_3(n)\) & \(\lambda_3(n)\) \\
\midrule\noalign{}
\endhead
\bottomrule\noalign{}
\endlastfoot
2 & log 2 & \(-1\) & 2 log 2 \\
3 & log 3 & 0 & log 3 \\
4 & log 2 & 1 & 0 \\
5 & log 5 & \(-1\) & 2 log 5 \\
7 & log 7 & 1 & 0 \\
8 & log 2 & \(-1\) & 2 log 2 \\
9 & log 3 & 0 & log 3 \\
11 & log 11 & \(-1\) & 2 log 11 \\
\end{longtable}

An integer such as 6 has weight zero because it is not a prime power. At
4 the weight vanishes for a different reason: the quadratic character
has returned to +1.

\subsection{1.3 From a summatory count to a smoothed
error}\label{from-a-summatory-count-to-a-smoothed-error}

Let z denote a genuine prime-sum cutoff, and put

\[
\begin{gathered}
A_{d,q}(z)=\sum_{n\le z}\lambda_{d,q}(n).
\end{gathered}
\]

This is a staircase: every selected prime power adds its weight. The
smoothed remainder is

\[
\begin{gathered}
R_{d,q}(z)=
\sum_{n\le z}\lambda_{d,q}(n)\left(\frac1n-\frac1z\right)
-\frac{\log z}{\varphi(q)}-c_{d,q}.
\end{gathered}
\]

The constant c depends on the fixed character and modulus and is chosen
with the source's centering convention. It is not adjusted separately at
each cutoff.

The smoothing has an elementary integral interpretation:

\[
\begin{gathered}
R_{d,q}(z)=
\int_1^z\frac{A_{d,q}(t)-t/\varphi(q)}{t^2}\,dt-c_{d,q}.
\end{gathered}
\]

Indeed, the jump at n contributes its weight throughout the interval
from n to z, and integrating \(t^{-2}\) over that interval gives
\(1/n-1/z\). Thus R measures an integrated discrepancy from the expected
prime-power count.

For example, without a residue-class restriction,

\[
\begin{gathered}
A_{3,1}(6)=2\log2+\log3+2\log5,
\end{gathered}
\]

\[
\begin{gathered}
\sum_{n\le6}\lambda_3(n)\left(\frac1n-\frac16\right)
=\frac23\log2+\frac16\log3+\frac1{15}\log5.
\end{gathered}
\]

These expressions precede the subtraction of the logarithmic main term
and centering constant.

\subsection{1.4 What y means in the place-dependent
kernel}\label{what-y-means-in-the-place-dependent-kernel}

The source uses the same letter y in different functions. In R(y), it is
a cutoff. In \(S(y,\tau)\), it is a budget whose ratio to a place weight
determines the effective cutoff. Write the latter budget as Y here to
keep these roles visible:

\[
\begin{gathered}
\tau'=u(-n)\tau,\qquad
S(Y,\tau)=\sum_{n\le a}\lambda_d(n)
\left(\frac Yn-\kappa(\tau')\right)_+,\qquad 0\le Y\le a.
\end{gathered}
\]

The positive part means ``keep the excess if it is positive; otherwise
put zero.'' A term can contribute only if

\[
\begin{gathered}
n<\frac{Y}{\kappa(\tau')}.
\end{gathered}
\]

Y is the available numerator budget. The weight at the shifted place
supplies the threshold. The shifted place \(\tau\prime\) depends on n,
so a fixed starting place need not have one fixed effective cutoff.

A constant-weight prototype makes the rescaling transparent. If every
threshold is K and z = Y/K lies between 1 and a, then

\[
\begin{gathered}
\sum_{n\le a}\lambda_d(n)\left(\frac Yn-K\right)_+
=Y\sum_{n\le z}\lambda_d(n)\left(\frac1n-\frac1z\right)
=Y\int_1^z\frac{A_{d,1}(t)}{t^2}\,dt.
\end{gathered}
\]

It is the same integrated prime count, evaluated at the rescaled cutoff
Y/K. Varying place weights replace that one threshold by a controlled
family of thresholds.

\subsection{1.5 Two places encoded by a simple
character}\label{two-places-encoded-by-a-simple-character}

Take the place-label group
\(\Phi=(\mathbb Z/4\mathbb Z)^\times=\{1,3\}\). Its nontrivial character
\(\eta_4\) has \(\eta_4(1)\) = 1 and \(\eta_4(3)\) = \(-1\). Give the
places the positive weights

\[
\begin{gathered}
\kappa(\tau)=7-5\eta_4(\tau),\qquad
\kappa(1)=2,\quad\kappa(3)=12.
\end{gathered}
\]

A simple character describes the weight profile, while the profile
itself is a positive integer-valued function. In particular
\(\kappa(1)\) is 2 rather than 1.

The two characters have different domains and jobs: \(\chi_3\) controls
the prime-power weights of the integer n; \(\eta_4\) describes the place
weights. For odd n, \(u(-n)\) is its residue class modulo 4; for even n
use the source's fallback convention \(u(-n)\) = 1.

In general, a and b are order budgets, x = a/b is the primary prime
cutoff, and \(x_1\) \textgreater{} x is a second, larger prime cutoff.
In this example set a = 60, b = 12 and \(x_1\) = 30, so x = 5. Take
\(\Phi_a\) = \{1\} and \(\Phi_b\) = \{3\}. Then the thresholds are b at
the b-place and a/\(x_1\) elsewhere:

\begin{minipage}{\linewidth}
\begin{longtable}[]{@{}
  >{\raggedright\arraybackslash}p{(\columnwidth - 4\tabcolsep) * \real{0.2727}}
  >{\raggedleft\arraybackslash}p{(\columnwidth - 4\tabcolsep) * \real{0.3636}}
  >{\raggedleft\arraybackslash}p{(\columnwidth - 4\tabcolsep) * \real{0.3636}}@{}}
\toprule\noalign{}
\begin{minipage}[b]{\linewidth}\raggedright
Shifted place \(\tau\prime\)
\end{minipage} & \begin{minipage}[b]{\linewidth}\raggedleft
\(\kappa(\tau\prime)\)
\end{minipage} & \begin{minipage}[b]{\linewidth}\raggedleft
Effective cutoff for Y = a = 60
\end{minipage} \\
\midrule\noalign{}
\endhead
\bottomrule\noalign{}
\endlastfoot
3 & 12 & 60/12 = 5 \\
1 & 2 & 60/2 = 30 \\
\end{longtable}
\end{minipage}

At \(n=Y/\kappa(\tau')\), the ramp \(Y/n-\kappa(\tau')\)
is zero. For Y = a, the two cutoff endpoints are therefore x and
\(x_1\), encoded inside the same kernel.

Now set the starting place to \(\tau\) = 3 and choose Y = \(\kappa(3)\)
= 12. Since the smallest threshold is 2, only n \textless{} 6 can
contribute. Among those integers with nonzero \(\lambda_3\), the
complete calculation is:

\begin{longtable}[]{@{}
  >{\raggedright\arraybackslash}p{(\columnwidth - 8\tabcolsep) * \real{0.1667}}
  >{\raggedleft\arraybackslash}p{(\columnwidth - 8\tabcolsep) * \real{0.2222}}
  >{\raggedleft\arraybackslash}p{(\columnwidth - 8\tabcolsep) * \real{0.2222}}
  >{\raggedleft\arraybackslash}p{(\columnwidth - 8\tabcolsep) * \real{0.2222}}
  >{\raggedright\arraybackslash}p{(\columnwidth - 8\tabcolsep) * \real{0.1667}}@{}}
\toprule\noalign{}
\begin{minipage}[b]{\linewidth}\raggedright
n
\end{minipage} & \begin{minipage}[b]{\linewidth}\raggedleft
Shifted place \(u(-n)3\)
\end{minipage} & \begin{minipage}[b]{\linewidth}\raggedleft
Threshold
\end{minipage} & \begin{minipage}[b]{\linewidth}\raggedleft
Positive ramp
\end{minipage} & \begin{minipage}[b]{\linewidth}\raggedright
Weighted contribution
\end{minipage} \\
\midrule\noalign{}
\endhead
\bottomrule\noalign{}
\endlastfoot
2 & 3 & 12 & 0 & 0 \\
3 & 3 & 12 & 0 & 0 \\
5 & 1 & 2 & \(12/5-2=2/5\) & \(4\log(5)/5\) \\
\end{longtable}

Therefore

\[
\begin{gathered}
\boxed{\ S(12,3)=\frac45\log5>0,\qquad S(2,1)=0\ }. \tag{E}
\end{gathered}
\]

Here Y equals the starting place weight in both evaluations. The first
is positive because the contributing term lands at the other,
smaller-weight place. The second is zero because no prime power of
nonzero weight can fit its smaller budget.

In the actual source,

\[
\begin{gathered}
\kappa(\tau)=\frac a{x_1}
+\left(b-\frac a{x_1}\right)\mathbf1_{\Phi_b}(\tau).
\end{gathered}
\]

The set \(\Phi_b\) is a prescribed sparse subset, not generally a single
full character class. The two-place character formula explains the
mechanism without replacing that source construction.

\subsubsection{1.5.1 Five distinctions exposed by the comparison}
\phantomsection\label{comparison-proposition}

\textbf{Proposition S (Five explicit obstructions to conflating the data).}
In the finite kernels of this note, the following replacements can
change the weighted count, destroy an own-budget gain, or fail the
stated field conditions:
\begin{enumerate}
\item identifying the optional residue modulus with the prime-character
conductor and retaining only its class 1;
\item reusing the character modulus as a place-label modulus without
checking the partner action and the extension degree;
\item substituting a real quadratic character for the source's
imaginary quadratic auxiliary character;
\item using the quadratic prime-power rule for a quartic character,
including after pairing conjugates;
\item choosing an odd quadratic character from the prime sum to describe the label
weight profile without checking the own-budget kernel.
\end{enumerate}
Each failure is exhibited by the explicit examples below. The
conclusion concerns the roles and compatibility of the data. Numerical
moduli, or character functions on different domains, can coincide in
some teaching models, as Appendices B and C illustrate.

\textit{Proof.}
(i) For the character of conductor 4, every integer in class 1 modulo
4 has character value 1. Its modified von Mangoldt weight is therefore
zero. The resulting zero count cannot have the logarithmic baseline
used for a coprime optional residue modulus (Appendix A.3).

(ii) With the two labels and weights of Section 1.5, replace the prime
character by the one of conductor 4 and retain the even fallback 1.
Every nonzero term either is a power of 2 or has residue 3 modulo 4.
The partner fixes the starting label, so every own-budget ramp is zero,
as in (A7). At field level, \(K=\mathbb Q(i)\) satisfies \(K(\zeta_4)=K\), so adjoining those roots of unity adds no embeddings.
This example concerns the own-budget evaluations; longer-budget
evaluations can be nonzero (Appendix A.5).

(iii) The even quadratic character modulo 5 belongs to the real field
in Appendix B.1. The imaginary field obtained by changing the sign
has discriminant \(-20\), and its character is the product in (B2),
of conductor 20. The values at 2 and 3 already distinguish the
characters, hence their prime-power weights.

(iv) The quartic character in Appendix B.8 gives complex weights
before conjugate pairing. After pairing, its factors at successive
powers of 2 are \(2,4,2,0\), while the quadratic factors are
\(2,0,2,0\), as in (B17). The even-power contribution differs.

(v) For the negative-discriminant character of conductor 8, use the
alternative profile in Appendix C.8 and the declared even fallback.
At every weighted odd prime power the character of its negative is
1, so the partner preserves the threshold. The own-budget ramp
vanishes term by term, giving (C17). \(\square\)

The calculations supporting this proposition are given in full in
the appendices. They are elementary obstructions, not a classification
of admissible theta data. In particular, equality of numerical moduli
alone is not the reason an example fails.

\subsection{1.6 Why a partner produces a
ramp}\label{why-a-partner-produces-a-ramp}

Read the ramp as what remains after paying the cheaper of two costs. An active direction with order
\(a\) is coupled to a partner with prescribed order
\(K=\kappa(-p^e\tau)\). Rubinstein explains two ways to remove the
coupling: a cost \(a/p^e\) on the active side, or a cost \(K\) on the
partner side. At the level of the leading valuation accounting, the
cheaper cost is their minimum. The remaining gain is therefore

\[
\begin{gathered}
\frac{a}{p^e}-\min\!\left(\frac{a}{p^e},K\right)
=\left(\frac{a}{p^e}-K\right)_+.
\end{gathered}
\]

This explains the shape of the ramp. Proving that compatible correction
matrices attain the claimed gain for all relevant couplings, primes and
twists, with bounded losses, is a further arithmetic estimate. The
minimum identity alone does not construct those matrices.

Return to the numerical example. For \(Y=12\), starting place \(3\), and
\(n=5\), the partner has weight 2. The gross budget is \(12/5\), the
cheaper removal cost is 2, and the surviving ramp is \(2/5\).
Multiplying by the prime-power weight \(\lambda_3(5)=2\log5\) gives
\(4\log5/5\). For \(n=2\) and \(n=3\) the partner weight is 12, so the
cheaper cost exhausts the gross budget and the ramp is zero. This
reinterprets the existing table; it does not claim that its small
numbers arise from actual theta couplings.

Appendices A.2 and B.2 give the concrete contrast behind this accounting: every ramified power contributes, whereas only odd powers of an inert prime contribute. The cost identity explains the positive part; the two technical remarks below explain the source's partner labels and a one-variable divisibility rate. The source must still prove the compatible coupled estimate.

\textbf{Technical remark on the partner labels.}
In the cost identity above, \(K\) denotes a threshold. In the following source notation it denotes the quadratic field.

A place is more than a label in the actual construction. Let
\(K=\mathbb Q(\sqrt{-d})\) and let \(\mathscr E=K(\zeta_{q_{\rm pl}})\)
be the cyclotomic CM field used to organize the coordinates. After
fixing one complex embedding of \(K\), the units \(\tau\) modulo
\(q_{\rm pl}\) label its extensions by specifying
\(\zeta_{q_{\rm pl}}\mapsto e^{2\pi i\tau/q_{\rm pl}}\). The theta
kernel has variables attached to these coordinates. Differentiating at a
place means differentiating in its assigned variables; it does not mean
differentiating the prime variable \(n\).

Here \(q_{\rm pl}\) denotes the place-label modulus. It differs from the
optional residue modulus \(q\) in Section 1.3. In the actual
construction a fixed congruence modulus divides the place-label modulus.
Our teaching example uses character modulus 3, place-label modulus 4,
and no congruence restriction in its prime sum.

At an inert prime \(p\), Frobenius acts on \(K\) by complex conjugation
and on roots of unity by the \(p\)-power map. For odd \(e\), the
resulting coordinate relation involves the partner \(-p^e\tau\),
together with complex conjugation of the partner coordinate. This is the
origin of the partner label in the theta couplings; it is not an
arbitrary permutation chosen to obtain a prime sum. See Rubinstein,
Lemma 6.1 and equation (12.13). In admissible data every prime dividing
\(q_{\rm pl}\) splits, so inert prime powers act on the unit labels. Our
two-place example in Section 1.5 also uses the specified fallback for even integers;
that convention belongs to the teaching kernel and does not make it
admissible theta data.

\textbf{Technical remark on the one-variable formal-group model.} Eto's Proposition 5.1
gives a useful model before the coupled theta estimate. At an inert
prime, after a suitable unramified base extension, use a coordinate for
the CM formal group with logarithm

\[
\begin{gathered}
\ell(X)=\sum_{j\ge0}p^{-j}X^{p^{2j}}.
\end{gathered}
\]

This is the height-two formal group over \(\mathbb Z_p\), or height one
as a formal module over the unramified quadratic extension. These
heights are structural integers, unrelated to the main term \(H\). If
\(\theta\) is an integral formal power series and \(\partial=d/d\ell\),
choose \(\varpi\) with \(v_p(\varpi)=1/(p^2-1)\). The series
\(\ell(\varpi X)/\varpi\) has integral coefficients and linear
coefficient 1, so its compositional inverse is integral. For an integer
\(r\ge1\), taking an \(r\)th derivative therefore gives

\[
\begin{gathered}
v_p(\partial^r\theta(0))\ge v_p(r!)-\frac{r}{p^2-1}
\ge\frac{p}{p^2-1}r-\lfloor\log_p r\rfloor-1.
\end{gathered}
\]

The factorial gain exceeds the rescaling cost by the rate

\[
\begin{gathered}
\alpha_p:=\frac1{p-1}-\frac1{p^2-1}
=\frac{p}{p^2-1}=\sum_{e\ge1,\ e\ \mathrm{odd}}p^{-e}.
\end{gathered}
\]

Thus odd prime powers already appear in the one-variable model. Eto
denotes this rate by \(\gamma_p\); we use \(\alpha_p\) to distinguish it
from our full chain gain \(\gamma_p\). This model explains a rate with a
logarithmic loss. It does not assert the coupled theta bound, nor the
sharper floor theorem for special elliptic functions.

\subsection{1.7 Why the size uses a Gaussian norm and a CM
period}\label{why-the-size-uses-a-gaussian-norm-and-a-cm-period}

The prime sum records divisibility. To compare it with size, one must
specify the norm and the scale of the function being differentiated.
Rubinstein's Section 7 explains why both choices matter.

For polynomials in one complex variable use the Gaussian inner product

\[
\begin{gathered}
\langle P,Q\rangle_{\rm G}
=\frac1\pi\int_{\mathbb C}P(z)\overline{Q(z)}e^{-|z|^2}\,dA(z).
\end{gathered}
\]

Angular integration makes distinct monomials orthogonal; radial
integration gives a factorial:

\[
\begin{gathered}
\langle z^r,z^s\rangle_{\rm G}=\delta_{rs}\,r!,\qquad
\left\|\sum_r c_rz^r\right\|_{\rm G}^2=\sum_r|c_r|^2r!.
\end{gathered}
\]

Consequently a Taylor monomial has squared length

\[
\begin{gathered}
\left\|\frac{f^{(r)}(0)}{r!}z^r\right\|_{\rm G}^2
=\frac{|f^{(r)}(0)|^2}{r!}.
\end{gathered}
\]

For a nonzero illustrative derivative of size roughly \(r!\) times a
geometric factor, this leaves one factorial in the squared norm, rather
than two. Its leading logarithmic size is then \(r\log r\). In the
elliptic CM model the sum of twice the forced inert-prime valuations has
the same leading order. This explains why the Gaussian norm makes a
matching comparison possible.

The qualifier ``illustrative'' matters. A meromorphic elliptic function
can be studied through its nearest poles. The theta function
differentiated in the actual construction is entire, and its derivative
bounds come from Gaussian growth. Its local exponential factor also
couples variables at different places. The divisibility rate for a
lemniscatic elliptic function cannot simply be assigned to every theta
derivative. The precise many-variable estimate, with its losses, remains
a source input; see Rubinstein, Section 6, ``Two kinds of CM
functions,'' and Section 12.

There is a second caution: division by \(r!\) in the Gaussian norm is
not free at finite primes. The rational number \(|f^{(r)}(0)|^2/r!\)
need not be integral even when the derivative is integral. Matching
sizes is not yet a product-formula argument. This is why the later
normalization and index estimates must keep track of denominators.

The period controls the next, linear term in the order. Replacing a
normalized function \(F(z)\) by \(F(z/\omega)\) multiplies its \(r\)th
derivative by \(\omega^{-r}\), and changes the logarithm of its squared
Taylor-monomial length by \(-2r\log|\omega|\). The scale of the CM
lattice therefore cannot be discarded.

For the modulus-one smoothed prime sum, the fixed centering constant is

\[
\begin{gathered}
c_{d,1}=\frac{L'}{L}(1,\chi_d)-\gamma_{\rm Euler}-1.
\end{gathered}
\]

\textbf{The centering constant in the worked examples.}
For a character \(\chi\), write \(F_\chi(s)=L(s,\chi)\) and use the same convention
\(c_\chi=F_\chi'(1)/F_\chi(1)-\gamma_{\rm Euler}-1\).
Appendices A.4, B.4 and C.4 give the following concrete denominators:
\begin{center}
\begin{tabular}{@{}lcc@{}}
\toprule
Character & \(F_\chi(1)\) & \(c_\chi+\gamma_{\rm Euler}+1\)\\
\midrule
\(\chi_4\)&\(\pi/4\)&\(4\beta'(1)/\pi\)\\
\(\chi_5\)&\(2\log\phi/\sqrt5\)&\(\sqrt5\,L_5'(1)/(2\log\phi)\)\\
\(\chi_+\)&\(\log(1+\sqrt2)/\sqrt2\)&\(\sqrt2\,L_+'(1)/\log(1+\sqrt2)\)\\
\(\chi_-\)&\(\pi/(2\sqrt2)\)&\(2\sqrt2\,L_-'(1)/\pi\)\\
\bottomrule
\end{tabular}
\end{center}
Here \(\phi=(1+\sqrt5)/2\). The logarithmic and angular integrals in Appendix C have the same denominator, so they make the distinction between real and imaginary fields visible in one calculation. These L-values give the denominators of the logarithmic derivatives; they do not evaluate the derivatives in the last column. A value at 1 alone does not determine the centering constant.

The reason for introducing that constant here is the matching of the next term in the order. The source's fixed period scale gives the relation below, whose normalization is explained in the technical remark. Its role can already be read from Stirling's formula.

With \(G_0=\log(M\operatorname{rd}_{\mathscr E}/(2\pi))\),

\[
\begin{gathered}
\log(M/\Omega)=1+c_{d,1}+G_0.
\end{gathered}
\]

Inserting this fixed normalization into the derivative-size budget of the next subsection
and using Stirling's formula gives

\[
\begin{gathered}
j(r)=\log(r!)+r\log(M/\Omega)
=r\log r+r(c_{d,1}+G_0)+O(\log(r+1)).
\end{gathered}
\]

The \(-r\) in Stirling's formula cancels the displayed \(+1\). The same
constant \(c_{d,1}\) now appears in the size budget and the prime-sum
baseline. This is the concrete reason that the two sides can match
beyond their leading factorial terms. The remaining terms from the
levels and place weights are handled by the prescribed auxiliary prime
and the actual construction estimates (Rubinstein, equations
(12.8)--(12.11)); the period formula does not finish that work.

\textbf{Technical remark on the source CM-period normalization.}
The normalization backing the preceding matching relation is the following.

For a prime \(d>3\) with \(d\equiv3\pmod4\), Rubinstein's
Chowla--Selberg normalization satisfies

\[
\begin{gathered}
|\omega_{\rm CS}|^2
=2\pi^2\exp\!\left(\gamma_{\rm Euler}
-\frac{L'}{L}(1,\chi_d)\right).
\end{gathered}
\]

Here \(L(s,\chi_d)\) is the Dirichlet \(L\)-function and
\(\gamma_{\rm Euler}\) is Euler's constant, distinct from the local gain
\(\gamma_p\). An actual geometric CM period also carries specified
algebraic and field-normalization factors. These must be accounted for,
rather than absorbed into an adjustable scalar. Rubinstein's equations
(7.10)--(7.11) package the scale used by the source as

\[
\begin{gathered}
\Omega=\exp\!\left(\gamma_{\rm Euler}
-\frac{L'}{L}(1,\chi_d)\right)\frac{2\pi}{\operatorname{rd}_{\mathscr E}},\\
\operatorname{rd}_{\mathscr E}=|\operatorname{disc}(\mathscr E)|^{1/[\mathscr E:\mathbb Q]}.
\end{gathered}
\]

Combining these two displayed normalizations gives the useful identity

\[
\begin{gathered}
\Omega=\frac{|\omega_{\rm CS}|^2}{\pi\operatorname{rd}_{\mathscr E}}.
\end{gathered}
\]

This relates the two specified scales; the algebraic factors of an
actual geometric CM period still require the source's normalization.

In the rest of the note, \(L\) without arguments denotes \(\log b\),
while \(L(s,\chi_d)\) retains its usual meaning as a Dirichlet
\(L\)-function.

\subsection{1.8 How these budgets enter the determinant
comparison}\label{how-these-budgets-enter-the-determinant-comparison}

Return now to the source's admissible data and its character \(\chi_d\).
There are two uses of S:

\begin{longtable}[]{@{}
  >{\raggedright\arraybackslash}p{(\columnwidth - 4\tabcolsep) * \real{0.3333}}
  >{\raggedright\arraybackslash}p{(\columnwidth - 4\tabcolsep) * \real{0.3333}}
  >{\raggedright\arraybackslash}p{(\columnwidth - 4\tabcolsep) * \real{0.3333}}@{}}
\toprule\noalign{}
\begin{minipage}[b]{\linewidth}\raggedright
Evaluation
\end{minipage} & \begin{minipage}[b]{\linewidth}\raggedright
Budget being tested
\end{minipage} & \begin{minipage}[b]{\linewidth}\raggedright
Role
\end{minipage} \\
\midrule\noalign{}
\endhead
\bottomrule\noalign{}
\endlastfoot
\(S(a,\tau)\) at the a-places & The common long budget a & Its excess
over the expected value enters \(T_D\) \\
\(S(\kappa(\tau),\tau)\) at all places & The prescribed budget at each
starting place & Its divisibility contribution enters the common main
height H \\
\end{longtable}

The numerator in the second row is \(\kappa(\tau)\), but the subtracted
threshold remains \(\kappa(u(-n)\tau)\). These must not be identified.

Let m be the number of lifts, k the initial unitary rank, \(\Phi\) the
infinite places, \(\Phi_a\) the a-places, A their number, and f =
\(\lvert\Phi\rvert\). Put a = xb and L = log b, where x is the primary
cutoff and \(x_1\) \textgreater{} x is the larger cutoff. The source's
derivative-size budget and long-budget baseline are

\[
\begin{gathered}
j(h)=\log(h!)+h\log(M/\Omega),\qquad
S_0=a\left(\log a-\frac1f\sum_{\tau\in\Phi}\log\kappa(\tau)+c_{d,1}\right).
\end{gathered}
\]

Here M is the prescribed product of two level primes and \(\Omega\) is
the fixed CM period normalization. The factorial term records the
differentiation cost in the Taylor estimates; the second term records
order-dependent scaling. The function j is a size budget, not the exact
norm of every derivative.

The baseline \(S_0\) subtracts the mean logarithmic threshold,
equivalently the logarithm of the geometric mean of the place weights.
Its centering constant is the same fixed c used for the modulus-one
prime sum. The two quantities compared later are

\[
\begin{gathered}
T_D=\sum_{\tau\in\Phi_a}\bigl(S(a,\tau)-S_0\bigr),\qquad
H=mk\sum_{\tau\in\Phi}\bigl(j(\kappa(\tau))-S(\kappa(\tau),\tau)\bigr).
\end{gathered}
\]

The source's \path{mainAmount} is H, and its \path{totalRemainder}
is \(T_D\). The term H is fixed by the same datum on both sides of the
comparison. It is not a Néron--Tate height and cannot be fitted
afterwards to make the bounds match.

The lift count m is an arithmetic multiplicity parameter. It is
different from the order of vanishing of a local auxiliary function in
the finite-field Stepanov method {[}5{]}.

The first term \(j(\kappa(\tau))\) measures the archimedean size budget
for a derivative of the prescribed order. The second,
\(S(\kappa(\tau),\tau)\), measures the corresponding arithmetic gain.
Their difference, summed and multiplied by mk, defines H. This is why
the same place weights appear on both sides of the comparison.

The local gains are recorded prime by prime. For an inert prime p let
\(I_p\) be the positive odd exponents and \(v_p\) = 1; for the ramified
prime p = d take all positive exponents and \(v_d\) = 1/2. Define

\[
\begin{gathered}
s_p(Y,\tau)=v_p\sum_{e\in I_p}
\left(\frac{Y}{p^e}-\kappa(u(-p^e)\tau)\right)_+,\\
\gamma_p=m\left(\sum_{\tau\in\Phi_a}s_p(a,\tau)
+k\sum_{\tau\in\Phi}s_p(\kappa(\tau),\tau)\right),
\end{gathered}
\]

\[
\begin{gathered}
\mathcal G=\sum_{p\in\mathcal P}\gamma_p\log p.
\end{gathered}
\]

The set \(\mathcal P\) consists of the nonsplit primes \(p<x_1\). The
prescribed weights satisfy \(a/x_1\le\kappa(\tau)\le a\), and the sums
use \(0\le y\le a\). Thus every ramp at \(p\ge x_1\) vanishes, and the
positive place weights make the exponent sums finite. Split primes
contribute zero. The exponent \(\gamma_p\) is a prescribed chain gain;
the formulas alone do not prove that the theta chain attains it.

\subsection{1.9 A dictionary for Rubinstein's
outline}\label{a-dictionary-for-rubinsteins-outline}

The following quantities describe the same accounting in the two
expositions. The dictionary concerns their definitions and
normalizations; it does not transfer a proof of the retained
construction inputs.

\begin{longtable}[]{@{}
  >{\raggedright\arraybackslash}p{(\columnwidth - 4\tabcolsep) * \real{0.3333}}
  >{\raggedright\arraybackslash}p{(\columnwidth - 4\tabcolsep) * \real{0.3333}}
  >{\raggedright\arraybackslash}p{(\columnwidth - 4\tabcolsep) * \real{0.3333}}@{}}
\toprule\noalign{}
\begin{minipage}[b]{\linewidth}\raggedright
This note
\end{minipage} & \begin{minipage}[b]{\linewidth}\raggedright
Rubinstein
\end{minipage} & \begin{minipage}[b]{\linewidth}\raggedright
Meaning
\end{minipage} \\
\midrule\noalign{}
\endhead
\bottomrule\noalign{}
\endlastfoot
\(S(Y,\tau)\) & \(s_{\rm fin}(y,\tau)\) & Place-dependent sum of
prime-power ramps \\
\(S_0\) & \(s_{\rm main}\) & Long-budget baseline \\
\(T_D\) & \(\mathrm{rem}\) & Sum of the signed excesses at active
places \\
\(j(r)\) & \(s_\infty(r)\) & Derivative-size budget \\
\(H\) & \(h_{\rm main}=h\) & Common main term \\
\(V\) & \(E\) & Final error allowance \\
\(D_T\) & \(D\) & Target dimension \\
\(\Delta\) & \(\delta\) & Logarithmic index allowance \\
\end{longtable}

Rubinstein also uses \(H\) for a Gram determinant. In this note \(H\)
always denotes the common main term; a Gram determinant will be denoted
\(\mathscr D\). Our \(E\) in Proposition 2 is a separate local
normalization-error sum, not Rubinstein's final error allowance. The
elementary modulus \(q\) in Section 1.3 must likewise be distinguished
from the place-label modulus \(q_{\rm pl}\). The integer n indexes prime
powers in Sections 1--2, but denotes the size of the selected target
family in Section 5. The summatory function \(A_{d,q}(z)\) differs from
the integer \(A=|\Phi_a|\); z is a real cutoff in Section 1.3 and a
complex integration variable in Section 1.7. We use \(\mathcal U\) for
the scalar error allowance and reserve U and its indexed versions for
correction matrices.

\clearpage

\subsection{1.10 Symbols at a glance}\label{symbols-at-a-glance}

\small

\begin{longtable}[]{@{}
  >{\raggedright\arraybackslash}p{(\columnwidth - 2\tabcolsep) * \real{0.5000}}
  >{\raggedright\arraybackslash}p{(\columnwidth - 2\tabcolsep) * \real{0.5000}}@{}}
\toprule\noalign{}
\begin{minipage}[b]{\linewidth}\raggedright
Symbol
\end{minipage} & \begin{minipage}[b]{\linewidth}\raggedright
Role in this note
\end{minipage} \\
\midrule\noalign{}
\endhead
\bottomrule\noalign{}
\endlastfoot
\(\chi_d(n)\); \(\eta_4(\tau)\) & Quadratic character on integers;
character used to encode the two-place teaching profile \\
\(n\); \(\tau\in\Phi\) & Prime-sum integer; place label (n later counts
target forms in Section 5) \\
\(\kappa(\tau)\); \(Y\) & Prescribed positive order at a place;
numerator budget supplied to the ramp \\
\(d\); \(q\); \(q_{\rm pl}\) & Quadratic-character parameter; residue
modulus; place-label modulus \\
\(a,b\); \(x=a/b\); \(x_1\) & Order budgets; primary cutoff; second,
larger cutoff \\
\(A_{d,q}(z)\); \(R_{d,q}(z)\) & Summatory prime-power count; its
centered smoothed remainder at real cutoff z \\
\(S(Y,\tau)\); \(S_0\) & Place-dependent ramp sum; its long-budget
baseline \\
\(m\); \(k\) & Number of lifts; initial unitary rank \\
\(f=|\Phi|\); \(A=|\Phi_a|\) & Number of places; number of active
a-places \\
\(M\); \(\Omega\) & Product of prescribed level primes; fixed CM
scale \\
\(j(r)\); \(H\) & Derivative-size budget; common main term used on both
sides \\
\(T_D\) & Signed excess of long-budget prime sums at the active
places \\
\(\gamma_p\); \(\mathcal G\) & Prescribed gain at p; weighted sum
\(\sum_p\gamma_p\log p\) \\
\(\epsilon_p\); \(E\); \(W\) & Local error; its log-prime weighted sum;
rounding allowance \\
\(c_B\); \(U_{p,\iota}\) & Common rational normalization; local square
row-correction matrix \\
\(L=\log b\); \(\mathcal U=faL^3\); \(V=faL^4\) & Logarithmic scale;
scalar local-error allowance; final norm-error allowance \\
\(F_{\rm src}\); \(P_g\) & Short integral source form; normalized
translated Poincaré map \\
\(\sigma\); \(N_\sigma\) & Field automorphism; squared terminal-class
norm with conjugated coordinates \\
\(D_T\); \(n\) in Section 5 & Target dimension; number of selected
independent target forms \\
\(C\); \(\Delta\); \(J\) & Logarithmic squared-covolume budget;
logarithmic index budget; per-dimension index allowance \\
\(\mathscr D\); \(U\) & Gram determinant; explicit row-correction matrix
in the rational examples \\
\end{longtable}

\normalsize

\clearpage

\section{2 The gain identity produces the signed
excess}\label{the-gain-identity-produces-the-signed-excess}

\textbf{Proposition 1.} With the preceding definitions,

\[
\begin{gathered}
2\mathcal G=m\sum_{\tau\in\Phi_a}S(a,\tau)
+mk\sum_{\tau\in\Phi}S(\kappa(\tau),\tau),
\end{gathered}
\]

and consequently

\[
\begin{gathered}
\boxed{\ H-mT_D+2\mathcal G
=mA S_0+mk\sum_{\tau\in\Phi}j(\kappa(\tau))\ }. \tag{1}
\end{gathered}
\]

\textbf{Proof.} At an inert prime, \(1-\chi_d(p^e)\) equals two for odd e
and zero for even e. At p = d it equals one. These are precisely twice
the local weights defining \(s_p\). Regrouping the von Mangoldt sum by
prime powers gives the first identity. Substitute it, H and \(T_D\) into
the left side of (1). The sums \(S(a,\tau)\) and
\(S(\kappa(\tau),\tau)\) cancel, leaving its right side.

This is Adriazola's equation (9.5), corresponding to the source lemmas
\path{two_mul_sum_gain_mul_log} and
\path{mainAmount_sub_add_two_mul_sum_gain}. The factor one half
at the ramified prime is required. Omitting it doubles the ramified
contribution and breaks the identity.

Equation (1) is the bookkeeping bridge: subtracting the finite gain from
the chain's archimedean jet budget produces \(-mT_D\) together with the
common height H. It is distinct from the substantive estimate asserting
that the constructed chains possess that budget and gain.

\section{3 A common rational normalization and its local
corrections}\label{a-common-rational-normalization-and-its-local-corrections}

The local gains generally hold on submodules of controlled index. This
is why the construction needs both a norm bound and an index bound.

A simple lattice example explains the distinction. The lattices
\(\mathbb Z\) and p\(\mathbb Z\) have the same rank, but p\(\mathbb Z\)
has index p in \(\mathbb Z\). Its basis vector p has squared length
\(p^2\). More generally, for a full-rank sublattice M of a Euclidean
lattice L with index I,

\[
\begin{gathered}
\operatorname{covol}(M)=I\operatorname{covol}(L),\qquad
\det\operatorname{Gram}(M)=I^2\det\operatorname{Gram}(L).
\end{gathered}
\]

The Gram determinant is the squared volume of the parallelepiped spanned
by the basis. On the logarithmic scale, clearing an index I costs 2 log
I. It does not remove a vector-space dimension.

The source's \path{IndexLe} assertion is a uniform local correction
budget for the given family and its allowed twists. It is more elaborate
than a single global sublattice, but its correction matrices have the
same squared-determinant effect. This explains the coefficient two on
the index budget in the determinant comparison.

\textbf{Proposition 2.} Fix a finite family of source vectors and linear
lift maps indexed by allowed twists \(\xi\). Suppose that for each prime
p and identification \(\iota\), one integral square correction matrix
\(U_{p,\iota}\) with nonzero determinant puts the row combinations into
a submodule on which every allowed twist has normalized valuation at
least \(\gamma_p-\epsilon_p\). The same matrix must work for all those
twists. Suppose the nonzero gain and error data are supported on a
finite set \(\mathcal P\prime\). Put

\[
\begin{gathered}
q_p=\lfloor\gamma_p-\epsilon_p\rfloor,\qquad
c_B=\prod_{p\in\mathcal P'}p^{-q_p},\qquad
E=\sum_{p\in\mathcal P'}\epsilon_p\log p,\qquad
W=\sum_{p\in\mathcal P'}\log p.
\end{gathered}
\]

Then those same row combinations of the normalized lifts are integral at
p for every allowed twist. Any prescribed bound on the valuations of
their correction determinants is unchanged. Moreover,

\[
\begin{gathered}
\log c_B\le-\mathcal G+E+W. \tag{2}
\end{gathered}
\]

\textbf{Proof.} The normalization subtracts \(q_p\) from the p-adic
valuation. Thus the corrected vectors have valuation at least

\[
\begin{gathered}
\gamma_p-\epsilon_p-\lfloor\gamma_p-\epsilon_p\rfloor\in[0,1).
\end{gathered}
\]

Linearity keeps the row matrix unchanged when the lift is multiplied by
\(c_B\). Integrality therefore follows, with the original determinant
cost. For (2), use \(-\lfloor t\rfloor\le-t+1\) and sum with the
positive weights log p.~At primes outside \(\mathcal P\prime\) the
scalar is a unit and the assumed integral corrections remain valid.

The rational number \(c_B\) is chosen once. It is fixed by every complex
field automorphism. Correction matrices may depend on the prime and
identification, but they precede the allowed twist. This preserves the
quantifier order needed by the twisted lattice.

There is no assertion that \(c_B\) makes every lifted integral source
vector integral without corrections. The source's \path{IndexLe}
assertion measures the remaining cost of correcting the actual selected
family. Passing from source correction bounds to all selected translates
is another required input.

\section{4 Why the squared norm cancels the
gain}\label{why-the-squared-norm-cancels-the-gain}

Inequalities written with log N are understood as the corresponding
squared-norm bounds \(N\le\exp(\text{bound})\), allowing zero images.
Suppose an integral spanning family has an unnormalized squared norm
bound at every translate and conjugate of the form

\[
\begin{gathered}
\log N_\sigma(\text{unnormalized lift})
\le H-mT_D+2\mathcal G+E_\infty.
\end{gathered}
\]

Multiplication by \(c_B\) adds 2 log \(c_B\). Proposition 2 therefore
gives

\[
\begin{gathered}
\log N_\sigma(\text{normalized lift})
\le H-mT_D+E_\infty+2E+2W. \tag{3}
\end{gathered}
\]

The gain disappears with its exact coefficient. A single log \(c_B\)
would leave an uncancelled copy of \(\mathcal G\).

Adriazola's normalization has

\[
\begin{gathered}
\mathcal U=faL^3,\quad V=faL^4,\quad
E_\infty=x^{99}+2\mathcal U,\quad E\le \mathcal U,\quad W\le b.
\end{gathered}
\]

The remaining error in (3) is at most \(x^{99}+4\mathcal U+2b\). The
construction-scale conditions used here include \(x\ge1\), \(f\ge1\),
\(a=xb\), \(L\ge128\) and, crucially, \(x^{99}\le b\). Adriazola states
after equation (9.12) that this last bound follows from the stronger
admissibility inequalities

\[
\begin{gathered}
10^6\log x\le\log x_1,\qquad
10^6\log x_1\le L=\log b.
\end{gathered}
\]

Indeed \(99\log x\le10^{12}\log x\le L\). Since \(b\le fa\), the full
comparison is

\[
\begin{gathered}
x^{99}+4\mathcal U+2b
\le fa(3+4L^3)\le faL^4=V.
\end{gathered}
\]

The condition \(L\ge128\) alone does not imply \(x^{99}\le b\). These
scale conditions establish the short-form bound; Theorem 3 below assumes
that bound and needs only the conditions stated in its own hypotheses.

Write \(F_{\rm src}\) for a selected short integral source form and
\(P_g\) for the normalized Poincaré map followed by the allowed
translate indexed by \(g\) in the finite residue group. Thus
\(P_gF_{\rm src}\) is a target form, not a prime-counting function. For
a field automorphism \(\sigma\), \(N_\sigma\) denotes its squared
terminal-class norm after the trivial-twist chain and application of
\(\sigma\) to the prescribed algebraic coordinates. With this notation,
Adriazola's equation (9.12) gives the short-form conclusion

\[
\begin{gathered}
\boxed{\ \log N_\sigma(P_gF_{\rm src})\le H-mT_D+V\ }. \tag{4}
\end{gathered}
\]

The common seesaw scalar has already been removed before this
normalization, as described in Section 9.2 of Adriazola. It must not be
reintroduced as an adjustable factor when comparing the determinant
bounds.

The status of (4) is conditional on the actual short generators,
chain-size estimate, local gain submodules, projection estimate, and
normalization compatibility. Equations (1)--(3) explain their algebraic
interaction.

\section{5 The conditional determinant
estimate}\label{the-conditional-determinant-estimate}

\textbf{Theorem 3.} Suppose a single datum supplies an independent
family of n target forms in dimension \(D_T\), together with the same H
in the short-form and long-form estimates. Assume \(D_T\) \textgreater{}
0, \(m\ge1\), \(H\ge0\), V \textgreater{} 0, \(b\ge3\) and
\(L=\log b\ge128\). Suppose the logarithmic squared-covolume budget C
and index budget \(\Delta\) satisfy

\[
\begin{gathered}
\frac{D_T}{2}\le n\le D_T,\qquad
C\le n(H-mT_D+V),\qquad
D_T(H-3V)\le C+2\Delta,
\end{gathered}
\]

\[
\begin{gathered}
\Delta\le D_TJ,\qquad
J=10\mathcal U\log(1+2b^2),\qquad \mathcal U=faL^3,\quad V=faL^4.
\end{gathered}
\]

Then

\[
\begin{gathered}
\boxed{\ mT_D\le faL^5\ }. \tag{5}
\end{gathered}
\]

\textbf{Proof.} Combining the two covolume bounds gives

\[
\begin{gathered}
nmT_D\le(n-D_T)H+(n+3D_T)V+2D_TJ
\le D_T(4V+2J).
\end{gathered}
\]

The sign \(H\ge0\) and \(n\le D_T\) discard the first term. Since
\(D_T\le2n\) and \(4V+2J\ge0\),

\[
\begin{gathered}
mT_D\le8V+4J.
\end{gathered}
\]

For \(b\ge3\), \(1+2b^2\le b^3\), so \(J\le30\mathcal U L=30V\). Thus

\[
\begin{gathered}
mT_D\le128V=128faL^4\le faL^5.
\end{gathered}
\]

No sign assumption on \(T_D\) is used. Nor does the short-form Hadamard
bound require \(H-mT_D+V\) to be positive: the bound on each squared
length is its positive exponential.

This is the conditional determinant synthesis of Adriazola's Theorem
12.1. The index enters twice because the covolume convention is squared.
The arithmetic work lies in obtaining the hypotheses for the same family
with the same H, rather than in the subtraction.

\subsection{5.1 What the determinant lower bound has to
supply}\label{what-the-determinant-lower-bound-has-to-supply}

Chebyshev's principle compares the size of an integer with the prime
powers forced to divide it. A Gram determinant extends that comparison
to many independent vectors. If \(v_1,\ldots,v_n\) are independent in a
positive definite hermitian space, then

\[
\begin{gathered}
\mathscr D=\det(\langle v_i,v_j\rangle)>0,\qquad
\mathscr D\le\prod_{i=1}^n\|v_i\|^2.
\end{gathered}
\]

The second assertion is Hadamard's inequality. It explains the upper
bound \(C\le n(H-mT_D+V)\) once the short lifted vectors have been
constructed at every conjugate.

The lower bound is not the reverse of Hadamard. The product formula for
a nonzero algebraic number compares its archimedean sizes with its
finite valuations. Without further arithmetic information it does not
produce the particular term \(D_TH\). Controlling denominators alone
also does not identify that main term. Rubinstein emphasizes this
distinction at the end of Section 9: Theorem C must establish a lower
bound relative to the same \(H\) supplied by the upper-bound
construction.

There are two different rank requirements. The elementary subtraction in
Theorem 3 uses only \(n\ge D_T/2\). In Rubinstein's setup, equation
(8.1) and property (H3) of Section 8 impose a much fuller family for the
subsequent use of Theorem C,

\[
\begin{gathered}
n\ge(1-4/b^2)D_T.
\end{gathered}
\]

Its proof completes the selected family to a basis. Having few missing
vectors makes the size and denominator costs of that completion small.
One must not replace this source hypothesis by \(n\ge D_T/2\) merely
because the final subtraction uses the weaker inequality. Our theorem
assumes the required lower bound; it does not establish when that lower
bound is available.

\subsection{5.2 One fixed determinant and locally chosen
twists}\label{one-fixed-determinant-and-locally-chosen-twists}

Rubinstein's Section 14 explains the quantifiers behind the lower bound.
The product formula is applied to one fixed, untwisted Gram determinant
of a completed basis. To estimate its valuation at a chosen finite
place, the proof compares it with a suitable twisted determinant. The
auxiliary twist may depend on that place. The number to which the
product formula is applied does not change.

The index estimate must therefore hold simultaneously for the allowed
twists after the local row correction has been chosen. This is precisely
the order of quantifiers retained in Proposition 2. A correction chosen
separately for each twist is weaker and need not have the same cost;
Section 7 gives the elementary obstruction.

The remaining comparison involves auxiliary theta lifts, ratios of Hecke
\(L\)-values, congruence denominators and Euler-system bounds.
Rubinstein outlines this structure rather than proving Theorems A, B and
C in full (his page 6). Our note retains those arithmetic inputs as
well. Explaining their purpose is different from deriving them.

\subsection{5.3 Projection, integral correction and a Gram
determinant}\label{projection-integral-correction-and-a-gram-determinant}

The following calculation completes Eto's projection example {[}3,
Section 2.5{]}. It uses the ordinary Euclidean inner product on
\(\mathbb Q^2\). Let

\[
\begin{gathered}
u=(1,2),\qquad v=(2,-1),\qquad
P=\frac15\begin{pmatrix}1&2\\2&4\end{pmatrix},\qquad
Q=I-P=\frac15\begin{pmatrix}4&-2\\-2&1\end{pmatrix}.
\end{gathered}
\]

The vectors \(u,v\) are orthogonal with squared length 5. Direct
multiplication gives \(P^2=P\), \(Q^2=Q\) and \(PQ=0\), so \(P,Q\) are
the two orthogonal projections. They do not increase lengths.
Nevertheless, for \(e_1=(1,0)\),

\[
\begin{gathered}
z_1=Pe_1=\frac15(1,2),\qquad
z_2=Qe_1=\frac15(4,-2),\qquad z_1+z_2=e_1.
\end{gathered}
\]

The two rational vectors are independent. Their Gram matrix and
determinant are

\[
\begin{gathered}
G=\begin{pmatrix}1/5&0\\0&4/5\end{pmatrix},\qquad
\mathscr D=\det G=\frac4{25}.
\end{gathered}
\]

Positivity and independence alone have not made the determinant at least
1: the vectors have denominators. Clearing both vectors individually by
5 would work, but would use a row matrix of determinant 25. A smaller
common correction is

\[
\begin{gathered}
U=\begin{pmatrix}5&0\\1&1\end{pmatrix},\qquad
w_1=5z_1=u,\qquad w_2=z_1+z_2=e_1.
\end{gathered}
\]

It has determinant 5, and both corrected vectors are integral. The
complete determinant calculation is

\[
\begin{gathered}
UGU^{\mathsf T}=\begin{pmatrix}5&1\\1&1\end{pmatrix},\qquad
\det(UGU^{\mathsf T})=4=(\det U)^2\mathscr D.
\end{gathered}
\]

The correction is optimal for the module generated by these two listed
vectors. Indeed, \(az_1+bz_2\) is integral exactly when
\(a+4b\equiv0\pmod5\). This condition has index 5 in the coefficient
lattice \(\mathbb Z^2\), and the rows of \(U\) generate it. Thus the
logarithmic index cost is \(\log5\), and the squared-volume cost is
\(2\log5\).

For this example the product-formula lower bound reads

\[
\begin{gathered}
\log\mathscr D+2\log5=\log4\ge0.
\end{gathered}
\]

This explains both the denominator correction and its coefficient two.
It supplies no prescribed positive main term \(D_TH\): in this Euclidean
integer-coordinate setting a positive integral Gram determinant has
nonnegative logarithm, while Theorem C must establish a much more
specific lower bound for its constructed family.

\subsection{5.4 One fixed determinant and two local comparison
maps}\label{one-fixed-determinant-and-two-local-comparison-maps}

We can also make the changing local comparison explicit without changing
the global number. Take three rational maps on the same source
\(\mathbb Q^2\):

\[
\begin{gathered}
T_0=\operatorname{diag}(1/3,1/5),\qquad
T_3=\operatorname{diag}(1,1/5),\qquad
T_5=\operatorname{diag}(1/3,1).
\end{gathered}
\]

These are elementary comparison maps, not automorphic twists. For the
fixed source basis \(e_1,e_2\), put
\(\mathscr D_i=\det(T_i^{\mathsf T}T_i)\). Then

\[
\begin{gathered}
\mathscr D_0=\frac1{225},\qquad
\mathscr D_3=\frac1{25},\qquad
\mathscr D_5=\frac19.
\end{gathered}
\]

At the prime 3, \(T_3\) sends the basis into \(\mathbb Z_3^2\) and
\(\mathscr D_3\) is a 3-adic unit. At 5 the corresponding statements
hold for \(T_5\). Thus the local ratios recover the two valuations of
the same reference determinant:

\begin{longtable}[]{@{}
  >{\raggedright\arraybackslash}p{(\columnwidth - 6\tabcolsep) * \real{0.2500}}
  >{\raggedright\arraybackslash}p{(\columnwidth - 6\tabcolsep) * \real{0.2500}}
  >{\raggedright\arraybackslash}p{(\columnwidth - 6\tabcolsep) * \real{0.2500}}
  >{\raggedright\arraybackslash}p{(\columnwidth - 6\tabcolsep) * \real{0.2500}}@{}}
\toprule\noalign{}
\begin{minipage}[b]{\linewidth}\raggedright
Local place
\end{minipage} & \begin{minipage}[b]{\linewidth}\raggedright
Integral comparison
\end{minipage} & \begin{minipage}[b]{\linewidth}\raggedright
Determinant ratio
\end{minipage} & \begin{minipage}[b]{\linewidth}\raggedright
Valuation of the reference determinant
\end{minipage} \\
\midrule\noalign{}
\endhead
\bottomrule\noalign{}
\endlastfoot
\(3\) & \(T_3\) & \(\mathscr D_0/\mathscr D_3=1/9\) &
\(v_3(\mathscr D_0)=-2\) \\
\(5\) & \(T_5\) & \(\mathscr D_0/\mathscr D_5=1/25\) &
\(v_5(\mathscr D_0)=-2\) \\
\end{longtable}

At every other finite prime the reference determinant is a unit. The
product formula for this one rational number gives

\[
\begin{gathered}
\log|\mathscr D_0|=-2\log3-2\log5.
\end{gathered}
\]

It is legitimate to use a different comparison at each prime because the
identities estimate local valuations of the fixed \(\mathscr D_0\).
Applying a product formula to a collection of unrelated, changing
numbers would not do this.

The simultaneous row corrections can be seen as well. At 3 take
\(U_3=\operatorname{diag}(3,1)\), and at 5 take
\(U_5=\operatorname{diag}(1,5)\). At its designated prime each matrix
clears the rows for all three maps, not only for the chosen comparison.
Their local determinant valuations are 1, so the total logarithmic index
allowance is \(\Delta=\log3+\log5\). Globally
\(U=\operatorname{diag}(3,5)\) corrects the reference family to the
standard basis, giving

\[
\begin{gathered}
\log\mathscr D_0+2\Delta=0.
\end{gathered}
\]

In the theta argument the comparison ratios and their scalars must be
proved, and the same local correction must serve the permitted twists.
The small example explains the quantifiers and the product formula; it
does not supply those arithmetic ratios or the main term \(D_TH\).

\subsection{5.5 What local sharpness does and does not
say}\label{what-local-sharpness-does-and-does-not-say}

The upper construction needs lower bounds for valuations. The lower
determinant comparison also needs controlled sharpness: suitable
coefficients must not be excessively divisible. Eto describes this
complementary source statement in Section 5.3, and its use in Section
7.2. The coefficient can depend on the prime.

Even the order of quantifiers is visible with two integers. Among the
listed coefficients \(a_1=3,a_2=5\), for each \(p\in\{3,5\}\) there
exists an \(i\) with \(v_p(a_i)=0\). But neither listed coefficient is a
unit at both primes. The sum 8 is a common unit; forming it changes the
coefficient being tested and its size. Existence of local witnesses does
not itself give a common witness with every required degree and norm
bound.

Nor does sharpness of entries imply sharpness of a determinant. For any
prime \(p\) and integer \(N\ge1\), the matrix

\[
\begin{gathered}
B_N=\begin{pmatrix}1&1\\1&1+p^N\end{pmatrix}
\end{gathered}
\]

has all entries \(p\)-adic units, but \(\det B_N=p^N\). Its columns are
independent and its Euclidean Gram determinant is \(p^{2N}\).
Cancellation can make the determinant arbitrarily more divisible than
its individual entries suggest.

The source must therefore connect its coefficient witnesses to specific
nonzero periods and determinant identities, while retaining the same
norm normalization and denominator bounds. This is the arithmetic
content behind the shared main term. The elementary examples now account
for projection, integrality, local comparisons and cancellation; they
also show why none of these alone proves Theorem C.

\section{6 What arithmetic multiplicity means
here}\label{what-arithmetic-multiplicity-means-here}

A theta lift here is a linear integral transform built from a fixed
theta kernel, carrying forms from one automorphic space to another. A
chain of m lifts composes m such transforms. The analogy with Stepanov
concerns the accumulation of arithmetic divisibility along that chain;
it does not mean differentiating the prime variable n.

The three roles of m are now visible. The prescribed local gain
\(\gamma_p\) is linear in m. The gain identity converts that into
m\(T_D\). After the normalized determinant comparison, division by m
supplies the saving in the smoothed prime remainder.

Keep the quadratic character parameter d fixed and use q for the residue
modulus of Section 1.3 (the source writes this modulus as \(q_0\)). Thus
\(R_{d,q}\) is exactly the previously defined smoothed remainder. For
the larger cutoff \(x_1\), the source's two-cutoff identity and
place-count normalization give

\[
\begin{gathered}
R_{d,q}(x)\le
\frac{\varphi(q)L^6}{m}
+|R_{d,q}(x_1)|+L|R_{d,1}(x_1)|.
\end{gathered}
\]

The admissible data require \(\sqrt{x}\le m\le2\sqrt{x}\) and permit
\(L\le2x^\varepsilon\) at sufficiently large cutoffs. Hence their first
term is at most

\[
\begin{gathered}
64\varphi(q)x^{-1/2+6\varepsilon}.
\end{gathered}
\]

Rubinstein's Sections 10 and 14 explain the compatibility of this choice
with reported construction costs. The comparison-operator estimates have
total cost \(O(fm^2bL^2)\); the denominator estimates and the
exceptional auxiliary-prime cost have bounds of order \(O(fm^2bL)\).
Against allowances \(V=fxbL^4\) and \(\mathcal U=fxbL^3\), respectively,
taking \(m\) of order \(\sqrt{x}\) leaves logarithmic room. These are
upper-bound estimates imported from the construction, not independently
established bounds in this note. They explain a permissible scale; they
do not prove that every construction must incur those costs or that the
scale is universally optimal.

The larger-cutoff errors and the analytic implication for Dirichlet
zeros remain separate inputs. No optimization theorem asserting a
universal cost \(Ax/m+Bm\) is derived here.

The direct size-versus-divisibility explanation is Chebyshev's
principle, as Rubinstein stresses. The comparison with Stepanov is
complementary and precise at the level of mechanism: an auxiliary
construction gains more vanishing or divisibility as its multiplicity
parameter grows, while a common size budget bounds what remains. On the
arithmetic side, the gain includes controlled local index costs and
simultaneous twist corrections. It is not an identification of a
hyperelliptic curve, a Jacobian height pairing, or a Frobenius spectrum
inside the source.

\subsection{6.1 Why a one-sided remainder bound reaches the zero
theorem}\label{why-a-one-sided-remainder-bound-reaches-the-zero-theorem}

For a Dirichlet character \(\psi\), the function
\(L(s,\psi)=\sum_{n\ge1}\psi(n)n^{-s}\) is initially defined for
\(\operatorname{Re}s>1\) and then continued analytically, with the usual
pole for the principal character. Dirichlet GRH places its zeros in
\(0<\operatorname{Re}s<1\) on \(\operatorname{Re}s=1/2\).

The required analytic implication is the one-sided criterion explained
by Rubinstein, Sections 1--4, and Eto, Section 3. The smoothed remainder
is signed: the arithmetic comparison bounds it from above, and does not
give a two-sided estimate. If \(R(x)\le x^{\beta-1}\) eventually, then

\[
\begin{gathered}
e^{\beta t}-e^tR(e^t)\ge0
\end{gathered}
\]

for sufficiently large \(t\). Landau's principle applies to the
transform of this positive majorant. The meromorphic transform of the
smoothed prime sum is expressed through logarithmic derivatives of
Dirichlet \(L\)-functions, whose zeros give poles. The residue signs are
part of the argument; a one-sided upper bound alone would not justify
absolute convergence of the Mellin transform of \(R\).

The auxiliary quadratic twists enter with the opposite sign and could
cancel the pole one wants to exclude. For each hypothetical zero to the
right of \(1/2\), the cited zero-density argument selects one fixed
admissible quadratic character whose twists have no zeros in the
relevant box. The construction supplies the prime-remainder bound for
that fixed choice. The positivity criterion then excludes the
hypothetical zero. The functional equation supplies reflection across
the critical line. These analytic results complete the logical route
from the conditional arithmetic comparison to Dirichlet GRH; they are
explained here as attributed inputs, not reproved.

\section{7 Counterexamples that delimit the
statement}\label{counterexamples-that-delimit-the-statement}

\textbf{A gain on a submodule is not a gain on every source vector.} Let
the source be \(\mathbb Z_p\), the good submodule p\(\mathbb Z_p\), and
the lift the identity. Valuation at least one holds on the good
submodule. The normalizer \(p^{-1}\) does not send the source vector 1
to an integral vector. Multiplying the row by p repairs this, at
determinant cost p.~Discarding that index cost would make Proposition 2
false.

\textbf{Corrections that depend on the twist can require a larger common
budget.} In \(\mathbb Z_p^2\) consider two normalized maps sending a
vector to its first coordinate divided by p and its second coordinate
divided by p.~Their integral preimages each have index p.~The
intersection is p\(\mathbb Z_p^2\), of index \(p^2\). Each map
separately has a correction of determinant valuation one, but every
common square row correction has determinant valuation at least two.
Thus ``for every twist there exists a correction of cost one'' does not
imply ``there exists one correction of cost one for every twist.''

\textbf{Rounding towards zero is not the floor.} If
\(\gamma_p-\epsilon_p=-1/2\), the correct exponent is \(-1\). Rounding
it to zero leaves a negative residual valuation and can fail to clear
denominators.

\textbf{A mismatch of main heights survives cancellation.} Replacing H
in the long-form estimate by a different \(H\prime\) adds
\(D_T(H-H\prime)\) to the remainder budget. Agreement of terminology or
dimensions does not eliminate that term. The construction must establish
the same normalization.

These are structural controls, not proposed defects of the source.

\section{8 Scope and attribution}\label{scope-and-attribution}

\begin{longtable}[]{@{}
  >{\raggedright\arraybackslash}p{(\columnwidth - 2\tabcolsep) * \real{0.5000}}
  >{\raggedright\arraybackslash}p{(\columnwidth - 2\tabcolsep) * \real{0.5000}}@{}}
\toprule\noalign{}
\begin{minipage}[b]{\linewidth}\raggedright
Component
\end{minipage} & \begin{minipage}[b]{\linewidth}\raggedright
Status
\end{minipage} \\
\midrule\noalign{}
\endhead
\bottomrule\noalign{}
\endlastfoot
Prime-power regrouping and the signed gain identity & Algebraic proof
above; exact toy checks include inert and ramified contributions \\
Common rational normalization & Proved under the stated local gain and
correction hypotheses \\
Squared-norm gain cancellation & Exact consequence of the normalization
and retained raw norm bound \\
Conditional determinant inequality & Proved above from same-family and
same-height inputs \\
Actual gains, spanning, rank and determinant lower bounds for theta data
& Retained construction inputs \\
Simultaneous validity on one datum at every large cutoff & Required by
Adriazola's Corollary 12.2 \\
Gaussian monomial norm, ramp identity and one-variable rate & Elementary
derivations above; formal-group model attributed to Eto \\
Projection, rank-two Gram and two-prime comparison examples & Exact
calculations in Sections 5.3--5.5 \\
Even-conductor character, partner degeneracy and four-place gain & Elementary calculations in Appendix A; no admissible theta realization claimed \\
Even quadratic character, quartic characters and genus-two CM example & Finite gain calculations and elementary integral in Appendix B; geometric CM example separate from the source construction \\
Paired conductor-8 characters, L-values and CM endomorphism & Elementary calculations in Appendix C; finite kernels not asserted to be source-admissible theta data \\
Period matching and reported quadratic chain costs & Explained from
Rubinstein; construction normalizations and estimates retained \\
Square-root scale as an optimal choice & Not established by these
reductions \\
New number-field hyperelliptic RH or BSD consequence & No such claim \\
\end{longtable}

Adriazola's Appendix E records seventeen remaining hypothesis groups for
the written reconstruction, with substantial deductions inside several
groups. This is not a claim of seventeen defects in the Lean argument.
For the analytic conclusion, the inputs must hold simultaneously on one
selected datum at each sufficiently large cutoff for each fixed
permissible parameter pair and scale exponent.

Rubinstein {[}2{]} and Eto {[}3{]} explain the common-main-term
architecture, period matching and the role of Theorem C. The present
contribution is an explicit sequence of worked examples and algebraic
reductions: the modulo-3 prime-power count, the two-place kernel, the
normalization with its quantifier order, and the rank-two determinant
calculations. These calculations clarify how the construction inputs are
used. Their underlying algebra is standard.

CM elliptic curves occur here as sources of functions, periods and local
divisibility. This role does not identify their own Hasse--Weil zero
problem or BSD invariants with the Dirichlet prime-sum problem.

The finite-field Stepanov comparison concerns a mechanism of auxiliary
construction and competing costs. No higher-genus geometric realization
or universal optimality theorem is established here.

\subsection{8.1 The five inputs in one conditional implication}
\phantomsection\label{conditional-route}

The following statement records the quantifiers and separates the
construction from its elementary consequences. It does not assert
that the inputs have been established here.

\textbf{Theorem H (Conditional route to Dirichlet GRH).}
Assume the following five inputs for the auxiliary pairs \((d,q)\)
permitted by the source, with the quadratic character fixed when the
cutoff varies.
\begin{description}
\item[(H1) Simultaneous data and scales.]
For every fixed permitted pair and every sufficiently small
\(\varepsilon>0\), at every sufficiently large integer cutoff
\(x\) there is one datum satisfying all quantitative hypotheses of
Sections 4--5, with
\(\sqrt{x}\le m\le2\sqrt{x}\) and \(L\le2x^\varepsilon\).
The datum may depend on the cutoff, but it is shared by all estimates
at that cutoff.
\item[(H2) The upper construction.]
For that datum the source forms, spanning and rank assertions, local
gains and simultaneous denominator corrections satisfy the inputs of
Sections 2--4, producing the short integral family with bound (4).
\item[(H3) The lower comparison.]
That same family, with the same main height, satisfies the determinant
and index hypotheses of Theorem 3, including its dimension and
nonnegativity hypotheses.
\item[(H4) The two-cutoff analytic conversion.]
The conversion in Section 6 applies to the bound (5) for these data.
In addition, their larger-cutoff errors obey
\[
|R_{d,q}(x_1)|+L|R_{d,1}(x_1)|
\le C_{d,q,\varepsilon}\,x^{-1/2+6\varepsilon}
\]
at all sufficiently large integer cutoffs, where the constant is
independent of the cutoff.
\item[(H5) Fixed-twist pole exclusion.]
For every hypothetical nontrivial Dirichlet zero \(\rho\) with
\(\operatorname{Re}\rho>1/2\), the analytic criterion and
zero-density selection described in Section 6.1 provide a fixed
permitted pair and a number
\(1/2<\beta<\operatorname{Re}\rho\) for which an eventual upper
bound \(R_{d,q}(t)\le t^{\beta-1}\) is impossible.
The chosen pair is independent of \(t\).
\end{description}
Then Dirichlet GRH follows.

\textit{Proof.}
For a fixed permitted pair, (H1)--(H3) allow Theorem 3 at each large
integer cutoff. The conversion and the scale calculation of Section 6,
together with (H4), give
\[
R_{d,q}(x)\le
\bigl(64\varphi(q)+C_{d,q,\varepsilon}\bigr)
x^{-1/2+6\varepsilon}.
\]
This uses only the signed upper estimate and imposes no positivity
condition on the total remainder.

The integer-cutoff bound extends to real cutoffs. The prime-power
weights lie between 0 and twice the von Mangoldt function, so
\(A_{d,q}(t)\le2t\log t\) for \(t\ge2\). The staircase-integral
formula gives, almost everywhere,
\[
R_{d,q}'(t)=\frac{A_{d,q}(t)}{t^2}
            -\frac1{\varphi(q)t},\qquad
|R_{d,q}'(t)|\le\frac{2\log t+1}{t}.
\]
Thus interpolation over one unit interval adds only
\(O(\log t/t)\). For a hypothetical zero, take the fixed pair and
\(\beta\) in (H5), and then choose
\(6\varepsilon<\beta-1/2\). The strict exponent gap absorbs the
fixed constants and the interpolation error, yielding
\(R_{d,q}(t)\le t^{\beta-1}\) eventually, a contradiction.
The Dirichlet functional equation reflects any nontrivial zero left
of the critical line to one on the right, completing the implication.
\(\square\)

The unproved content is explicit in the assumptions: the actual upper
and lower constructions, their simultaneous applicability, the
larger-cutoff control and the fixed-twist analytic criterion. The
examples and normalization lemmas explain how those inputs would be
used; the classical analytic inputs in (H4)--(H5) are still retained,
not reproved in this revision.

\section{9 Reproducibility}\label{reproducibility}

The supplementary archive contains six exact-arithmetic mathematical checkers in Python and
JavaScript, expected outputs, a verification register and a
SHA-256 manifest. The checks cover the prime-power regrouping, floor
normalization, squared-norm cancellation, signed determinant inequality,
the modulo-3 smoothing and ramp examples, the modulus-4, modulus-5 and modulus-8 character calculations in Appendices A--C, and the rank-two calculations of Section 5. The modulus-4 and modulus-5 checkers each compare local prime-power gains with the full kernel at 244 budget/place pairs; the modulus-8 checker does this for both characters, giving 488 pairs. The modulus-5 checker also verifies the quartic character table, the two-cutoff formulas, the algebraic identities used to evaluate its Dirichlet L-function at 1, and the cyclotomic relations of the geometric example. For modulus 8, the paired integral antiderivatives, residue-class projectors, two-cutoff sums, gain vectors and the algebraic formulas for a CM two-isogeny are also checked. The ramified half-weights occur at 2 in Appendices A and C and at 5 in Appendix B. These algebraic checks do not certify analytic remainder estimates or the source construction. Equalities between prime sums are compared through
rational coefficients of logarithms of primes. The scripts use standard
libraries and do not require a Lean installation.

These checks detect errors in the worked examples and support their
transcription. They do not construct admissible theta data or verify the
source's analytic estimates. No new Lean build, kernel replay or
declaration-closure audit was performed for this note. The retained
construction hypotheses have the status specified in Section 8. The
source revision and correspondence are recorded in reference {[}4{]} and
in the supplementary source register.

An additional structural check preserves every pre-reorganization display-math block, the bodies of Sections 2--7, the mathematical bodies of Appendices A--C and the complete scope/status table. Its purpose is to detect accidental changes during reordering. The manuscript is identified by its SHA-256 hash in a plain text record; the ancillary directory contains no duplicate TeX sources.

\section{10 Conclusion}\label{conclusion}

The initial staircase counts selected prime powers. Smoothing integrates
that count; the place-dependent ramp separates the large differentiation
order from the effective prime cutoff. In the actual construction, the
ramp records divisibility left after paying for a coupling to a
Frobenius partner. The Gaussian norm and the fixed CM-period scale
supply the matching size budget.

The lifts repeat the prime-sum excess \(m\) times. Short integral source
forms, enough independent translates, and the arithmetic lower
determinant bound must concern the same family. Only then can their
common main term be eliminated. The remaining index appears twice
because the determinant is a squared volume. Taking the permitted \(m\)
of square-root size gives the required saving in the normalized prime
remainder; the separately retained analytic reduction converts that
bound into the Dirichlet zero statement.

The comparison across conductors is part of this explanation. Modulus 4 isolates the ramified power rule and a degenerate partner action; modulus 5 separates a real quadratic character from quartic characters and CM geometry; modulus 8 holds all finite budgets fixed while changing the character. Proposition S collects the resulting obstructions. The paired conductor-8 integrals give concrete denominators for the logarithmic derivatives that enter the shared centering. Their values do not determine the source's period or its determinant lower bound.

The dependency structure can be read in one diagram. The top row
consists of retained construction inputs. The determinant subtraction
and its normalization are proved in this note; the final analytic
implication is attributed to the source expositions.

\begin{center}
\setlength{\unitlength}{1pt}
\begin{picture}(430,250)
\put(0,200){\framebox(130,45){\parbox{122pt}{\centering\small A\\Short integral\\lifted forms}}}
\put(150,200){\framebox(130,45){\parbox{122pt}{\centering\small B\\Enough independent\\translates}}}
\put(300,200){\framebox(130,45){\parbox{122pt}{\centering\small C\\Periods, twists and\\denominator bounds}}}
\put(65,200){\vector(4,-1){140}}
\put(215,200){\vector(0,-1){35}}
\put(365,200){\vector(-4,-1){140}}
\put(125,125){\framebox(180,40){\parbox{172pt}{\centering\small Same family and same main term\\Determinant comparison}}}
\put(215,125){\vector(0,-1){25}}
\put(125,65){\framebox(180,35){\parbox{172pt}{\centering\small $mT_D\le faL^5$}}}
\put(215,65){\vector(0,-1){25}}
\put(65,0){\framebox(300,40){\parbox{292pt}{\centering\small $m\asymp\sqrt{x}$: one-sided prime-remainder bound\\Analytic reduction: the Dirichlet zero theorem}}}
\end{picture}
\end{center}

The worked examples establish what the symbols mean and why
denominators, simultaneous corrections and sharpness cannot be
suppressed. The main arithmetic theorem remains recognizable as an input
with a precise task: produce the lower bound relative to the same \(H\).
This is the endpoint of the exposition, with the construction estimates
and analytic inputs still attributed to their sources.

\clearpage
\appendix
\section{Appendix A. An even conductor: the quadratic character modulo 4}
\label{appendix-modulus4}

This example follows the route of Section 1 with a different prime
character. It also shows why the character modulus, the optional
residue modulus and the place-label modulus must be chosen separately.
All prime sums and local gain identities below are finite elementary
calculations. The example does not instantiate the source's full
admissibility conditions.

The residue and partner calculations below give cases (i) and (ii) of \hyperref[comparison-proposition]{Proposition S}. Their full numerical details remain part of the comparison.

\subsection{A.1 The character, its parity and its field}

Write \(\chi_4\) for the primitive quadratic character of conductor 4:
\[
\chi_4(n)=\left(\frac{-4}{n}\right)=
\begin{cases}
0,&2\mid n,\\
1,&n\equiv1\pmod4,\\
-1,&n\equiv3\pmod4.
\end{cases}
\]
The subscript denotes its conductor, not a prime discriminant parameter
of the source. Multiplicativity follows from the multiplication table
of \((\mathbb Z/4\mathbb Z)^\times\); extension by zero handles even
factors. The value \(\chi_4(3)=-1\) rules out induction from either
proper divisor 1 or 2 of 4. Although its conductor is even, the
character itself is \emph{odd}, since \(\chi_4(-1)=-1\).
Its quadratic field is \(K=\mathbb Q(i)\), of discriminant \(-4\).
These conventions agree with the LMFDB entry 4.3 {[}6{]}.

The prime 2 ramifies in \(\mathbb Z[i]\), as
\(2=-i(1+i)^2\). An odd prime splits when \(p\equiv1\pmod4\)
and is inert when \(p\equiv3\pmod4\): the criterion is whether
\(X^2+1\) has a root modulo \(p\). Thus the prime character encodes
the square CM field, while the subsequent place character will encode
a different, positive weight profile.

\subsection{A.2 Every power of the ramified prime contributes}

Set \(\lambda_4(n)=\Lambda(n)(1-\chi_4(n))\). For a prime power,
\[
\lambda_4(p^e)=
\begin{cases}
\log2,&p=2,\ e\ge1,\\
2\log p,&p\equiv3\pmod4,\ e\text{ odd},\\
0,&\text{otherwise}.
\end{cases}                                                    \tag{A1}
\]
It vanishes at integers which are not prime powers. In particular,
\(\chi_4(2^e)=0\) for every \(e\ge1\); it never returns to 1 at
an even power. This distinguishes the ramified prime 2 from inert
odd primes.

\begin{center}
\begin{tabular}{@{}rrrrl@{}}
\toprule
\(n\)&\(\Lambda(n)\)&\(\chi_4(n)\)&\(\lambda_4(n)\)&Reason\\
\midrule
2&\(\log2\)&0&\(\log2\)&ramified\\
3&\(\log3\)&\(-1\)&\(2\log3\)&inert, odd exponent\\
4&\(\log2\)&0&\(\log2\)&ramified\\
5&\(\log5\)&1&0&split\\
6&0&0&0&not a prime power\\
7&\(\log7\)&\(-1\)&\(2\log7\)&inert, odd exponent\\
8&\(\log2\)&0&\(\log2\)&ramified\\
9&\(\log3\)&1&0&inert, even exponent\\
11&\(\log11\)&\(-1\)&\(2\log11\)&inert, odd exponent\\
16&\(\log2\)&0&\(\log2\)&ramified\\
\bottomrule
\end{tabular}
\end{center}

\subsection{A.3 Counting, smoothing and an optional congruence}

With no congruence restriction, put
\[
A_{4,1}(z)=\sum_{n\le z}\lambda_4(n),\qquad
B_4(z)=\sum_{n\le z}\lambda_4(n)\left(\frac1n-\frac1z\right).
\]
At the cutoff 10, the contributing integers are exactly 2, 3, 4, 7
and 8. Therefore
\[
\begin{split}
A_{4,1}(10)&=3\log2+2\log3+2\log7,\\
B_4(10)&=\frac{23}{40}\log2+\frac7{15}\log3+\frac3{35}\log7.
\end{split}                                                     \tag{A2}
\]
For example, the coefficient of \(\log2\) in the second line is
\(1/2+1/4+1/8-3/10=23/40\). As in Section 1.3, integrating the
staircase gives the exact identity
\[
B_4(z)=\int_1^z\frac{A_{4,1}(t)}{t^2}\,dt.
\]
An integer at the upper endpoint has zero smoothing weight. For a
constant threshold \(K_0>0\), and \(1\le Y/K_0\le a\),
\[
\sum_{n\le a}\lambda_4(n)\left(\frac Yn-K_0\right)_+
=YB_4(Y/K_0).                                                   \tag{A3}
\]
This rescaling is an identity of finite sums, independent of any
estimate for the prime count.

For comparison, take the permitted optional modulus \(q=3\), coprime
to 4, and restrict to \(n\equiv1\pmod3\). At the same cutoff the
contributing integers are 4 and 7, giving
\[
\begin{split}
A_{4,3}(10)&=\log2+2\log7,\\
\sum_{\substack{n\le10\\ n\equiv1\ (3)}}
\lambda_4(n)\left(\frac1n-\frac1{10}\right)
&=\frac3{20}\log2+\frac3{35}\log7.
\end{split}                                                     \tag{A4}
\]
The analogous restriction \(n\equiv1\pmod4\) would kill the entire
weighted count, because \(\chi_4(n)=1\) there. It cannot be used with
the source's baseline \(\log z/\varphi(4)\). This is one concrete
reason for retaining the coprimality condition on the optional modulus.

\subsection{A.4 The Dirichlet beta function fixes the centering}

The character's Dirichlet \(L\)-function is
\[
\beta(s):=L(s,\chi_4)
=\sum_{r\ge0}\frac{(-1)^r}{(2r+1)^s},\qquad \operatorname{Re}s>1.
\]
Applying the standard Euler product {[}7{]} gives, in the same half-plane,
\[
\beta(s)=\prod_{p\equiv1\ (4)}(1-p^{-s})^{-1}
          \prod_{p\equiv3\ (4)}(1+p^{-s})^{-1}.
\]
Taking logarithmic derivatives and subtracting yields
\[
\begin{split}
-\frac{\zeta'}{\zeta}(s)+\frac{\beta'}{\beta}(s)
&=\sum_{n\ge1}\frac{\lambda_4(n)}{n^s}\\
&=\frac{\log2}{2^s-1}
 +2\sum_{p\equiv3\ (4)}\frac{p^{-s}\log p}{1-p^{-2s}}.
\end{split}                                                     \tag{A5}
\]
Expanding the geometric series on the last line recovers (A1),
including every power of 2. Also \(\beta(1)=\pi/4\), by the
alternating arctangent series, so its logarithmic derivative is defined
at 1. With the centering convention of Section 1.7, the remainder is
\[
\begin{gathered}
c_{4,1}=\frac{\beta'}{\beta}(1)-\gamma_{\rm Euler}-1,\qquad
R_{4,1}(z)=B_4(z)-\log z-c_{4,1},\\
R_{4,1}(10)=\frac{23}{40}\log2+\frac7{15}\log3
 +\frac3{35}\log7-\log10-c_{4,1}.
\end{gathered}                                                   \tag{A6}
\]
The constant belongs to the fixed character; it cannot be chosen anew
at cutoff 10. Formula (A5) identifies the elementary analytic object.
It does not establish a remainder estimate or the analytic reduction
of Section 6.1.

\subsection{A.5 Why reusing the place modulus 4 gives zero}

Temporarily reuse the two labels \(\{1,3\}\), the weights
\(\kappa(1)=2,\kappa(3)=12\), and the convention
\(u(-n)=-n\pmod4\) for odd \(n\), \(u(-n)=1\) for even \(n\).
Call this teaching kernel \(\widetilde S_4\), to distinguish it from
the one below. Whenever \(\lambda_4(n)\ne0\), either \(n=2^e\),
so the fallback is 1, or \(n=p^e\equiv3\pmod4\), so \(-n\equiv1\).
Every contributing integer consequently fixes its starting place.
For \(n\ge2\),
\[
\left(\frac{\kappa(\tau)}n-\kappa(u(-n)\tau)\right)_+
=\left(\frac{\kappa(\tau)}n-\kappa(\tau)\right)_+=0,
\]
and hence
\[
\widetilde S_4(\kappa(\tau),\tau)=0\qquad(\tau=1,3).            \tag{A7}
\]
The longer-budget kernel need not vanish. The vanishing in (A7)
concerns precisely the own-budget evaluations entering the main height.

There is a field-level distinction as well: for \(K=\mathbb Q(i)\),
\(K(\zeta_4)=K\). The two unit classes modulo 4 cannot label two
extensions of one fixed embedding of \(K\). Moreover, 2 ramifies
rather than splits. Thus this reuse of the teaching labels neither
models the source's place field nor tests the source's theta estimates.
It illustrates that changing the prime character can change the
partner action even when the displayed weight table stays the same.

\subsection{A.6 A separate place modulus gives a nonzero example}

Now take the place-label modulus \(q_{\rm pl}=5\), while keeping the
prime character \(\chi_4\) and taking no optional congruence restriction.
The prime 5 splits in \(K\), since \(5=(2+i)(2-i)\). Also
\(K(\zeta_5)=\mathbb Q(\zeta_{20})\) has degree 4 over \(K\),
so its four extensions of a fixed embedding can indeed be labelled by
\(\Phi=(\mathbb Z/5\mathbb Z)^\times\).

Use the quadratic \emph{place} character
\(\eta_5(1)=\eta_5(4)=1\), \(\eta_5(2)=\eta_5(3)=-1\), and set
\[
\kappa(\tau)=7-5\eta_5(\tau),\qquad
\begin{array}{c|rrrr}
\tau&1&2&3&4\\ \hline
\kappa(\tau)&2&12&12&2
\end{array}.
\]
Here \(\eta_5\) only specifies the place weights: the prime-power
weights remain \(\lambda_4\). In particular this is still the
modulus-4 prime-character example.

Take \(a=60\), \(b=12\), \(x=5\), \(x_1=30\),
\(\Phi_a=\{1,4\}\), \(\Phi_b=\{2,3\}\), and define
\[
S_4(Y,\tau)=\sum_{n\le60}\lambda_4(n)
 \left(\frac Yn-\kappa(u(-n)\tau)\right)_+,\qquad
u(-n)=\begin{cases}-n\pmod5,&5\nmid n,\\1,&5\mid n.\end{cases}
                                                                    \tag{A8}
\]
The fallback never contributes: multiples of 5 with nonzero
\(\Lambda(n)\) are powers of the split prime 5 and have
\(\lambda_4(n)=0\). Thus every nonzero term uses a unit partner,
including the powers of the ramified prime 2.

At \(Y=12\), only \(n<6\) can contribute. For starting place 2,
the complete list of candidates with nonzero prime-power weight is
\[
\begin{array}{c|c|c|c|c}
n&u(-n)2&\kappa(u(-n)2)&(12/n-\kappa)_+&\text{contribution}\\ \hline
2&1&2&4&4\log2\\
3&4&2&2&4\log3\\
4&2&12&0&0
\end{array}.
\]
Because \(\eta_5(-1)=1\), starting places with the same
\(\eta_5\)-value have the same kernel. We obtain
\[
\boxed{\ S_4(12,2)=S_4(12,3)=4\log2+4\log3,\qquad
S_4(2,1)=S_4(2,4)=0\ }.                                         \tag{A9}
\]
The gain is positive when a large starting budget lands at a smaller
partner threshold. This datum has a compatible split place modulus,
but its tiny budgets and its choice of half the places as b-places do
not satisfy the full source admissibility requirements.

\subsection{A.7 The two cutoffs inside one long-budget sum}

At starting place 1, the partner threshold is 12 for
\(n\equiv2,3\pmod5\), and 2 for \(n\equiv1,4\pmod5\).
The respective effective cutoffs at \(Y=60\) are 5 and 30.
The nonzero contributions are exactly
\[
\begin{array}{c|r|c|c}
n&\kappa(u(-n))&(60/n-\kappa)_+&\text{contribution}\\ \hline
2&12&18&18\log2\\
3&12&8&16\log3\\
4&2&13&13\log2\\
11&2&38/11&(76/11)\log11\\
16&2&7/4&(7/4)\log2\\
19&2&22/19&(44/19)\log19
\end{array}.
\]
Consequently
\[
\boxed{\ S_4(60,1)=S_4(60,4)
=\frac{131}{4}\log2+16\log3+\frac{76}{11}\log11
 +\frac{44}{19}\log19\ }.                                      \tag{A10}
\]
For an explicit residue-class formulation, define
\[
B_{4;5,r}(z)=\sum_{\substack{n\le z\\n\equiv r\ (5)}}
 \lambda_4(n)\left(\frac1n-\frac1z\right).
\]
Partitioning the integers in (A8) into their residue classes gives
\[
\begin{split}
S_4(60,1)=60\bigl(&B_{4;5,2}(5)+B_{4;5,3}(5)\\
                 &+B_{4;5,1}(30)+B_{4;5,4}(30)\bigr).
\end{split}                                                     \tag{A11}
\]
This is the two-cutoff identity before centering. Each residue class
has its own endpoint; replacing all four by a common cutoff would
change the sum. No asymptotic distribution statement is needed for
(A10) or (A11).

\subsection{A.8 Local regrouping and the half-weight at 2}

For this finite model, define
\[
\begin{split}
s_2(Y,\tau)&=\frac12\sum_{e\ge1}
 \left(\frac{Y}{2^e}-\kappa(u(-2^e)\tau)\right)_+,\\
s_p(Y,\tau)&=\sum_{\substack{e\ge1\\e\ \mathrm{odd}}}
 \left(\frac{Y}{p^e}-\kappa(u(-p^e)\tau)\right)_+
 \quad(p\equiv3\pmod4).
\end{split}
\]
For \(0\le Y\le60\), the weights \(\kappa\ge2\) make all active
prime powers smaller than 30, and (A1) proves
\[
S_4(Y,\tau)=2s_2(Y,\tau)\log2
 +2\sum_{p\equiv3\ (4)}s_p(Y,\tau)\log p.                       \tag{A12}
\]
The prime requiring the factor \(1/2\) is 2. Substituting the
conductor 4 for the source's ramified prime parameter would be wrong.

To check the whole gain accounting, set \(m=k=1\) and form
\[
\gamma_p=\sum_{\tau\in\{1,4\}}s_p(60,\tau)
          +\sum_{\tau\in\Phi}s_p(\kappa(\tau),\tau),\qquad
\mathcal G=\sum_p\gamma_p\log p,
\]
where split primes have \(s_p=0\). Direct local summation gives
\[
\begin{array}{c|rrrr}
p&2&3&11&19\\ \hline
\gamma_p&147/4&20&76/11&44/19
\end{array};
\qquad\gamma_p=0\text{ at all other primes}.
\]
For example, \(s_2(60,1)=(18+13+7/4)/2=131/8\), and
\(s_2(12,2)=4/2=2\). The two equal low-weight places and the two
equal high-weight places give \(\gamma_2=2(131/8)+2(2)=147/4\).
Equations (A9)--(A12) verify the prime-power gain regrouping concretely:
\[
\begin{split}
2\mathcal G
&=2S_4(60,1)+2S_4(12,2)\\
&=\frac{147}{2}\log2+40\log3+\frac{152}{11}\log11
 +\frac{88}{19}\log19.
\end{split}                                                     \tag{A13}
\]
This calculation verifies the prescribed gain coefficients. Realizing
them as valuations of actual theta lifts remains the construction
problem of the main text.

\subsection{A.9 A concrete CM model and the extent of the example}

The square CM symmetry also has the elementary elliptic model
\[
E:\ y^2=x^3-x,\qquad
\iota(x,y)=(-x,iy),\qquad \iota^2(x,y)=(x,-y).
\]
Substitution verifies that \(\iota\) preserves the equation. It fixes
the point at infinity, so its square is the elliptic involution
\([-1]\), providing the \(\mathbb Z[i]\)-action. The usual invariant
formula gives \(j(E)=1728\); the model is LMFDB 32.a3 {[}6{]}.
This supplies a concrete square-CM counterpart to the local discussion
of Section 1.7. Its degree-two Hasse--Weil \(L\)-function and the
degree-one Dirichlet function \(\beta(s)\) are different objects.

The transferable calculations are the complete prime-power weights,
the smoothed count, the dependence of the ramp on a separate partner
action, and the half-weight at the ramified prime. The special-period
normalization displayed in Section 1.7 for prime \(d>3\) is not
asserted here for discriminant \(-4\). Neither the elliptic model nor
the finite gain identity supplies the source's simultaneous theta
construction, determinant lower bound or analytic zero-exclusion
argument.

\clearpage
\section{Appendix B. Modulus 5: an even character and four residue classes}
\label{appendix-modulus5}

Modulus 5 adds a change of parity, a real quadratic unit and a pair of
complex characters to the worked examples. We first keep the quadratic
character, so that the prime-power weights remain nonnegative. We then
compute its smoothing and a finite place-dependent kernel, before
distinguishing the quartic characters and a related genus-two CM model.

The field and quartic-character comparisons give cases (iii) and (iv) of \hyperref[comparison-proposition]{Proposition S}. The integral calculation also supplies a concrete denominator for the centering table in Section 1.7.

\subsection{B.1 The quadratic field is real}

The nonprincipal quadratic character is
\[
\chi_5(n)=\left(\frac n5\right)=\left(\frac5n\right),\qquad
\begin{array}{c|rrrrr}
n\bmod5&0&1&2&3&4\\ \hline
\chi_5(n)&0&1&-1&-1&1
\end{array}.                                                     \tag{B1}
\]
The second symbol is the Kronecker symbol. Unlike \(\chi_3\) and
\(\chi_4\), this primitive character is even:
\(\chi_5(-1)=1\). Its field is
\(K_5=\mathbb Q(\sqrt5)\), with discriminant \(+5\), not
\(\mathbb Q(\sqrt{-5})\); see {[}8{]}. Writing
\(\phi=(1+\sqrt5)/2\), its ring of integers is
\(\mathbb Z[\phi]\), and \(\phi\) is a unit of norm \(-1\).
The polynomial \(X^2-X-1\) has discriminant 5. Thus 5 ramifies,
and the primes in classes 1 and 4 split, while those in classes 2 and
3 are inert. In particular 2 is inert.

Changing to the imaginary field changes the conductor:
\[
\operatorname{disc}\mathbb Q(\sqrt{-5})=-20,\qquad
\chi_{-20}=\chi_4\chi_5.                                        \tag{B2}
\]
Here the signed subscript denotes the discriminant. The character is
primitive of conductor 20 and odd. For example,
\(\chi_{-20}(2)=0\), \(\chi_{-20}(3)=1\), whereas
\(\chi_5(2)=\chi_5(3)=-1\). The two prime-counting kernels are
different. The CM construction in the main text therefore cannot be
specialized by simply replacing its imaginary quadratic character with
\(\chi_5\).

\subsection{B.2 Odd inert powers and all powers of 5}

Define \(\lambda_5(n)=\Lambda(n)(1-\chi_5(n))\). Multiplicativity
gives the complete prime-power rule
\[
\lambda_5(p^e)=
\begin{cases}
\log5,&p=5,\ e\ge1,\\
2\log p,&p\equiv2,3\pmod5,\ e\text{ odd},\\
0,&\text{otherwise}.
\end{cases}                                                     \tag{B3}
\]
As usual, integers which are not prime powers have weight zero.
Some first values are
\[
\begin{array}{c|r|c|l}
n&\chi_5(n)&\lambda_5(n)&\text{reason}\\ \hline
2&-1&2\log2&\text{inert}\\
3&-1&2\log3&\text{inert}\\
4&1&0&\text{even inert exponent}\\
5&0&\log5&\text{ramified}\\
7&-1&2\log7&\text{inert}\\
8&-1&2\log2&\text{odd inert exponent}\\
9&1&0&\text{even inert exponent}\\
11&1&0&\text{split}\\
13&-1&2\log13&\text{inert}\\
25&0&\log5&\text{ramified}
\end{array}.
\]
Although 2 has order four in the unit group modulo 5, its quadratic
character has order two: \(\chi_5(2^e)=(-1)^e\). This distinction
will matter for the quartic characters in Section B.8.

\subsection{B.3 An exact count and its smoothing}

Put
\[
A_{5,1}(z)=\sum_{n\le z}\lambda_5(n),\qquad
B_5(z)=\sum_{n\le z}\lambda_5(n)\left(\frac1n-\frac1z\right).
\]
At cutoff 10, exactly 2, 3, 5, 7 and 8 contribute, so
\[
\begin{split}
A_{5,1}(10)&=4\log2+2\log3+\log5+2\log7,\\
B_5(10)&=\frac{17}{20}\log2+\frac7{15}\log3
         +\frac1{10}\log5+\frac3{35}\log7.
\end{split}                                                     \tag{B4}
\]
The coefficient \(17/20\) is
\(2(1/2-1/10)+2(1/8-1/10)\). Integrating the staircase as before,
\[
B_5(z)=\int_1^z\frac{A_{5,1}(t)}{t^2}\,dt\qquad(z\ge1).        \tag{B5}
\]
The optional restriction \(n\equiv1\pmod4\) is coprime to the
character conductor. At cutoff 10 it retains only the term at 5:
\[
A_{5,4}(10)=\log5,\qquad
\sum_{\substack{n\le10\\ n\equiv1\ (4)}}\lambda_5(n)
 \left(\frac1n-\frac1{10}\right)=\frac1{10}\log5.
\]
In contrast, restricting to class 1 or 4 modulo 5 kills every weighted
term, because the quadratic character is 1 on those classes.

\subsection{B.4 A golden-ratio value, derived by integration}

Write \(L_5(s)=L(s,\chi_5)\). The defining series and Euler product
{[}7{]} give, for \(\operatorname{Re}s>1\),
\[
\begin{split}
L_5(s)&=\sum_{r\ge0}\left(
 (5r+1)^{-s}-(5r+2)^{-s}-(5r+3)^{-s}+(5r+4)^{-s}\right),\\
-\frac{\zeta'}{\zeta}(s)+\frac{L_5'}{L_5}(s)
 &=\frac{\log5}{5^s-1}
 +2\sum_{p\equiv2,3\ (5)}\frac{p^{-s}\log p}{1-p^{-2s}}.
\end{split}                                                     \tag{B6}
\]
The value at 1 can be evaluated without a class-number formula. The
partial sums of \(\chi_5\) are bounded, so its series at 1 converges;
integrating the generating series and taking its Abel limit gives
\[
L_5(1)=\int_0^1\frac{1-t-t^2+t^3}{1-t^5}\,dt
      =\int_0^1\frac{1-t^2}{1+t+t^2+t^3+t^4}\,dt.
\]
Since \(\phi^2=\phi+1\), the denominator factors as
\[
1+t+t^2+t^3+t^4
=(t^2+\phi t+1)(t^2+(1-\phi)t+1).
\]
Both factors are positive on \([0,1]\), and direct differentiation
shows
\[
\frac{d}{dt}\log\frac{t^2+\phi t+1}{t^2+(1-\phi)t+1}
=\frac{\sqrt5(1-t^2)}{1+t+t^2+t^3+t^4}.
\]
The ratio at 1 is \((2+\phi)/(3-\phi)=\phi^2\), and at 0 it is 1.
Consequently
\[
\boxed{\ L_5(1)=\frac{2\log\phi}{\sqrt5}>0\ }.                 \tag{B7}
\]
This also makes the logarithmic derivative at 1 well-defined. In the
centering convention already used,
\[
c_{5,1}=\frac{L_5'}{L_5}(1)-\gamma_{\rm Euler}-1,\qquad
R_{5,1}(z)=B_5(z)-\log z-c_{5,1}.                               \tag{B8}
\]
The real unit in (B7) does not supply the imaginary-CM period
normalization of Section 1.7. Nor does evaluating \(L_5(1)\) provide
an estimate for the remainder in (B8).

\subsection{B.5 Correlating prime classes and place labels}

For a finite teaching kernel take the abstract label group
\(\Phi=(\mathbb Z/5\mathbb Z)^\times\) and choose
\[
\begin{gathered}
\kappa(\tau)=7-5\chi_5(\tau),\qquad
\kappa(1)=\kappa(4)=2,\quad\kappa(2)=\kappa(3)=12,\\
a=60,\quad b=12,\quad x=5,\quad x_1=30,\qquad
\Phi_a=\{1,4\},\quad\Phi_b=\{2,3\}.
\end{gathered}
\]
Here the restriction of the same quadratic character to the label
group specifies the positive place weights. Its occurrence in
\(\lambda_5(n)\) still has a separate job. Define
\[
\begin{gathered}
u(-n)=\begin{cases}-n\pmod5,&5\nmid n,\\1,&5\mid n,\end{cases}\\
S_5(Y,\tau)=\sum_{n\le60}\lambda_5(n)
 \left(\frac Yn-\kappa(u(-n)\tau)\right)_+,
\qquad 0\le Y\le60.
\end{gathered}                                                   \tag{B9}
\]
Every contributing inert power has \(\chi_5(n)=-1\). Since
\(\chi_5(-1)=1\), its partner has the opposite weight class from
the starting label. Powers of 5 instead fix the label under the
specified fallback. At \(Y=12\), starting at label 2, the complete
list of candidates with nonzero weight and \(n<6\) is
\[
\begin{array}{c|c|c|c|c}
n&u(-n)2&\kappa(u(-n)2)&(12/n-\kappa)_+&\text{contribution}\\ \hline
2&1&2&4&8\log2\\
3&4&2&2&4\log3\\
5&2&12&0&0
\end{array}.
\]
Thus
\[
\boxed{\ S_5(12,2)=S_5(12,3)=8\log2+4\log3,\qquad
 S_5(2,1)=S_5(2,4)=0\ }.                                       \tag{B10}
\]
The extra \(4\log2\) relative to (A9) comes from 2 being inert
here and ramified there.

These are abstract labels, not four CM extensions of \(K_5\).
Indeed \(K_5\) is real and is already contained in
\(\mathbb Q(\zeta_5)\); that cyclotomic field has degree 2 over
\(K_5\). Also 5 is ramified and does not act on the unit labels.
Unlike the fallback in Appendix A's final model, the fallback here
affects nonzero terms. Replacing it by 2 adds
\((2/5)\log5\) to \(S_5(12,2)\). Formula (B9) therefore specifies
a finite arithmetic model, without asserting source admissibility.

\subsection{B.6 Two cutoffs and an explicit ramified correction}

Separate the ramified smoothing:
\[
B_5^{\rm ram}(z)=\log5\sum_{5^e\le z}
 \left(\frac1{5^e}-\frac1z\right).
\]
For this paragraph the finite sums \(B_5(z)\) and
\(B_5^{\rm ram}(z)\) are defined for every \(z>0\), and are zero
when \(z<1\). The partner rule gives, for \(0<Y\le60\),
\[
\begin{split}
S_5(Y,1)=S_5(Y,4)
 &=Y\left[B_5(Y/12)-B_5^{\rm ram}(Y/12)
                      +B_5^{\rm ram}(Y/2)\right],\\
S_5(Y,2)=S_5(Y,3)
 &=Y\left[B_5(Y/2)-B_5^{\rm ram}(Y/2)
                      +B_5^{\rm ram}(Y/12)\right].
\end{split}                                                     \tag{B11}
\]
At a low-weight starting label, inert terms see the larger threshold
12, and ramified terms see threshold 2. At a high-weight label their
roles reverse. This proves (B11) term by term, including zero-weight
endpoints.

At \(Y=60\), starting at label 1, the complete nonzero calculation is
\[
\begin{array}{c|c|c|c}
n&\kappa(u(-n))&(60/n-\kappa)_+&\text{contribution}\\ \hline
2&12&18&36\log2\\
3&12&8&16\log3\\
5&2&10&10\log5\\
25&2&2/5&(2/5)\log5
\end{array}.
\]
It follows that
\[
\boxed{\ S_5(60,1)=S_5(60,4)
 =36\log2+16\log3+\frac{52}{5}\log5\ }.                         \tag{B12}
\]
In (B11), this corresponds to
\[
B_5^{\rm ram}(5)=0,\qquad
B_5^{\rm ram}(30)=\left(\frac15-\frac1{30}
                         +\frac1{25}-\frac1{30}\right)\log5
                 =\frac{13}{75}\log5.
\]
The other starting class gives a second explicit long-budget value:
\[
\begin{split}
S_5(60,2)=S_5(60,3)
={}&67\log2+\frac{328}{9}\log3+\frac{92}{7}\log7\\
  &+\frac{68}{13}\log13+\frac{52}{17}\log17
   +\frac{28}{23}\log23.
\end{split}                                                     \tag{B13}
\]
In particular there is no ramified contribution in (B13): the first
power 5 is exactly its ramified cutoff, and every higher power exceeds
it. The distinction between a budget and its class-dependent cutoffs
is visible in both directions.

\subsection{B.7 Regrouping at the ramified prime 5}

For the kernel (B9), set
\[
\begin{split}
s_5(Y,\tau)&=\frac12\sum_{e\ge1}
 \left(\frac{Y}{5^e}-\kappa(u(-5^e)\tau)\right)_+,\\
s_p(Y,\tau)&=\sum_{\substack{e\ge1\\e\ \mathrm{odd}}}
 \left(\frac{Y}{p^e}-\kappa(u(-p^e)\tau)\right)_+
 \quad(p\equiv2,3\pmod5).
\end{split}
\]
Every active prime power is smaller than 30, and (B3) gives
\[
S_5(Y,\tau)=2s_5(Y,\tau)\log5
 +2\sum_{p\equiv2,3\ (5)}s_p(Y,\tau)\log p.                     \tag{B14}
\]
Taking \(m=k=1\) and the label sets in Section B.5, define
\[
\gamma_p=\sum_{\tau\in\{1,4\}}s_p(60,\tau)
          +\sum_{\tau\in\Phi}s_p(\kappa(\tau),\tau),\qquad
\mathcal G=\sum_p\gamma_p\log p,
\]
with \(s_p=0\) at split primes. The nonzero gain vector is
\[
\begin{array}{c|rrr}
p&2&3&5\\ \hline
\gamma_p&44&20&52/5
\end{array}.
\]
For example,
\(s_5(60,1)=(10+2/5)/2=26/5\), and the own-budget ramified
terms vanish. Hence the two low-weight labels give
\(\gamma_5=52/5\). Combining (B10) and (B12),
\[
\begin{split}
2\mathcal G
 &=2S_5(60,1)+2S_5(12,2)\\
 &=88\log2+40\log3+\frac{104}{5}\log5.
\end{split}                                                     \tag{B15}
\]
The factor one-half occurs at 5 here, whereas it occurred at 2 in
Appendix A. These are prescribed gain coefficients of the finite
kernel; no theta realization is inferred from their regrouping.

\subsection{B.8 What the quartic characters change}

The full character group modulo 5 is generated by \(\rho(2)=i\).
With \(\chi_0\) the principal character, its table on the units is
\[
\begin{array}{c|rrrr|c}
&1&2&3&4&\text{parity}\\ \hline
\chi_0&1&1&1&1&\text{even}\\
\rho&1&i&-i&-1&\text{odd}\\
\chi_5=\rho^2&1&-1&-1&1&\text{even}\\
\overline\rho&1&-i&i&-1&\text{odd}
\end{array}.
\]
All four characters are extended by zero to multiples of 5; the
properties of the quartic pair agree with {[}8{]}. Orthogonality gives
\[
\mathbf1_{n\equiv r\ (5)}
=\frac14\sum_{j=0}^3\overline{\rho^j(r)}\rho^j(n),
\qquad r\in\{1,2,3,4\},\quad \rho^0:=\chi_0.                  \tag{B16}
\]
Thus each single residue class requires the full character group,
whereas the union of the two inert classes uses only
\((\chi_0-\chi_5)/2\).

Using \(\Lambda(n)(1-\rho(n))\) instead of \(\lambda_5(n)\)
produces complex coefficients, already at 2 and 3. Pairing conjugates
makes the coefficients real and nonnegative, but changes the count:
at successive powers of 2 the factors are
\[
\begin{array}{c|rrrr}
e\bmod4&1&2&3&0\\ \hline
1-\chi_5(2^e)&2&0&2&0\\
2-\rho(2^e)-\overline\rho(2^e)&2&4&2&0
\end{array}.                                                     \tag{B17}
\]
The extra even-power contribution cannot be suppressed by treating
the quartic character as a quadratic one. A corresponding local gain
model would need its own justification.

\subsection{B.9 A genus-two CM counterpart and the source boundary}

There is a concrete geometric setting for the fifth-root symmetry.
The smooth projective model of
\[
C:\ y^2=x^5-1,\qquad \sigma(x,y)=(\zeta_5x,y)
\]
has genus two. Its holomorphic differentials satisfy
\[
\sigma^*(dx/y)=\zeta_5\,dx/y,\qquad
\sigma^*(x\,dx/y)=\zeta_5^2\,x\,dx/y.
\]
The induced endomorphism of its Jacobian therefore generates a copy
of \(\mathbb Q(\zeta_5)\) in the geometric rational endomorphism
algebra. Its degree is four, twice the Jacobian dimension, giving
complex multiplication; see McMullen, Theorem 14.3 {[}9{]}.
For \(v=\sigma+\sigma^{-1}\), the cyclotomic relation gives
\[
v^2+v-1=0,\qquad (v+1)^2-(v+1)-1=0.                            \tag{B18}
\]
Thus the real quadratic subfield is \(\mathbb Q(\sqrt5)\), and the
same unit polynomial as in (B7) appears inside the endomorphism algebra.
This is a geometric connection between the real field and a quartic
CM field, not an identification of their \(L\)-functions. The
Jacobian's Hasse--Weil \(L\)-function has degree four over
\(\mathbb Q\), while \(L_5(s)\) has degree one.

Finally, the target character and the auxiliary character in the
source have different roles. The Dirichlet \(L\)-functions of
\(\chi_5\), \(\rho\) and \(\overline\rho\) are legitimate targets
of the stated Dirichlet GRH endpoint. The auxiliary imaginary
quadratic character used to obtain a prime-remainder bound is chosen
separately. The real quadratic example above illustrates elementary
accounting; the genus-two Jacobian illustrates CM geometry. Neither
replaces the source's simultaneous theta construction, period
comparison or analytic zero-exclusion argument.

\clearpage
\section{Appendix C. The primitive quadratic characters modulo 8}
\label{appendix-modulus8}

This last worked example compares two primitive quadratic characters
with the same conductor and the same ramified prime. Their parity,
inert classes and quadratic fields differ. We keep the label weights
fixed when comparing the finite kernels, so that a change in the
prime character can be followed through every contribution.

The alternative weight profile gives case (v) of \hyperref[comparison-proposition]{Proposition S}; the paired integrals supply the real and imaginary denominators used in Section 1.7. The fixed-weight comparison isolates the prime character throughout.

\subsection{C.1 Two primitive characters, one real field and one CM field}

Use the signed discriminants to distinguish
\[
\chi_+(n):=\left(\frac8n\right),\qquad
\chi_-(n):=\left(\frac{-8}n\right).
\]
These are Kronecker symbols and both vanish at even integers. The
complete character group modulo 8, restricted to the units, is
\[
\begin{array}{c|rrrr|c|c}
&1&3&5&7&\text{parity}&\text{conductor}\\ \hline
\chi_0&1&1&1&1&\text{even}&1\\
\chi_4&1&-1&1&-1&\text{odd}&4\\
\chi_+&1&-1&-1&1&\text{even}&8\\
\chi_-&1&1&-1&-1&\text{odd}&8
\end{array}.                                                     \tag{C1}
\]
Here \(\chi_0\) is the principal character modulo 8, and \(\chi_4\)
is the character of Appendix A viewed modulo 8. In particular
\(\chi_- =\chi_4\chi_+\). The values at 1 and 5 differ for each
of \(\chi_\pm\), although \(1\equiv5\pmod4\). Thus neither
character is induced from modulus 4, or from a divisor of 4; both
have conductor 8.

Their fields are
\[
K_+=\mathbb Q(\sqrt2),\qquad K_-=\mathbb Q(\sqrt{-2}),\qquad
\operatorname{disc}(K_\pm)=\pm8.
\]
Indeed their integer rings are \(\mathbb Z[\sqrt{\pm2}]\), whose
bases \(1,\sqrt{\pm2}\) have discriminants \(\pm8\). The field
\(K_+\) is real and \(K_-\) is imaginary quadratic, hence CM.
For \(\zeta_8=e^{2\pi i/8}\), the identities
\[
\zeta_8+\zeta_8^{-1}=\sqrt2,\qquad
\zeta_8+\zeta_8^3=\sqrt{-2},\qquad\zeta_8^2=i
\]
place both fields inside the biquadratic field \(\mathbb Q(\zeta_8)\).
The conventions agree with the character and field records in
{[}10{]}. The word ``even'' for modulus 8 does not determine the
parity of either character.

\subsection{C.2 The same ramified prime, different inert classes}

For odd primes the splitting rules are
\[
\begin{array}{c|cc}
&\text{split classes modulo 8}&\text{inert classes modulo 8}\\ \hline
K_+&1,7&3,5\\
K_-&1,3&5,7
\end{array}.
\]
The prime 2 ramifies in both fields: up to a unit, its ideal is the
square of the ideal generated by \(\sqrt{\pm2}\). Define
\(\lambda_\pm(n)=\Lambda(n)(1-\chi_\pm(n))\). The common
prime-power rule is
\[
\lambda_\pm(p^e)=
\begin{cases}
\log2,&p=2,\ e\ge1,\\
2\log p,&p\text{ odd},\ \chi_\pm(p)=-1,\ e\text{ odd},\\
0,&\text{otherwise}.
\end{cases}                                                     \tag{C2}
\]
It vanishes at non-prime-powers. In particular
\[
\begin{array}{c|cc}
n&\lambda_+(n)&\lambda_-(n)\\ \hline
2&\log2&\log2\\
3&2\log3&0\\
4&\log2&\log2\\
5&2\log5&2\log5\\
7&0&2\log7\\
8&\log2&\log2\\
9&0&0\\
11&2\log11&0\\
13&2\log13&2\log13\\
16&\log2&\log2\\
25&0&0
\end{array}.
\]
All powers of 2 contribute even though the discriminant has absolute
value \(2^3\). There is no third-power restriction on the ramified
exponents.

\subsection{C.3 Counting and smoothing side by side}

Set
\[
A_\pm(z)=\sum_{n\le z}\lambda_\pm(n),\qquad
B_\pm(z)=\sum_{n\le z}\lambda_\pm(n)
 \left(\frac1n-\frac1z\right).
\]
At the same cutoff 10,
\[
\begin{split}
A_+(10)&=3\log2+2\log3+2\log5,\\
A_-(10)&=3\log2+2\log5+2\log7,\\
B_+(10)&=\frac{23}{40}\log2+\frac7{15}\log3+\frac15\log5,\\
B_-(10)&=\frac{23}{40}\log2+\frac15\log5+\frac3{35}\log7.
\end{split}                                                     \tag{C3}
\]
For example the common coefficient of \(\log2\) is
\(1/2+1/4+1/8-3/10=23/40\). As before,
\[
B_\pm(z)=\int_1^z\frac{A_\pm(t)}{t^2}\,dt\qquad(z\ge1).       \tag{C4}
\]
An optional residue modulus must be odd to be coprime to conductor 8.
With \(n\equiv1\pmod3\) and cutoff 10, the positive-discriminant
example retains only 4, while the negative-discriminant example
retains 4 and 7. Their smoothed sums are respectively
\(\frac3{20}\log2\) and
\(\frac3{20}\log2+\frac3{35}\log7\). This restriction is separate
from both the character conductor and the label modulus below.

\subsection{C.4 A logarithm and an angle from the same denominator}

Let \(L_\pm(s)=L(s,\chi_\pm)\). For
\(\operatorname{Re}s>1\), logarithmic differentiation of the Euler
product {[}7{]} gives
\[
-\frac{\zeta'}{\zeta}(s)+\frac{L_\pm'}{L_\pm}(s)
=\frac{\log2}{2^s-1}
 +2\sum_{\substack{p\ \mathrm{odd}\\\chi_\pm(p)=-1}}
       \frac{p^{-s}\log p}{1-p^{-2s}}.                           \tag{C5}
\]
The ramified Euler term is identical; the inert-prime sums differ.
At 1, bounded character partial sums justify the same Abel-limit
integration used in Appendix B:
\[
\begin{split}
L_+(1)&=\int_0^1\frac{1-t^2-t^4+t^6}{1-t^8}\,dt
       =\int_0^1\frac{1-t^2}{1+t^4}\,dt,\\
L_-(1)&=\int_0^1\frac{1+t^2-t^4-t^6}{1-t^8}\,dt
       =\int_0^1\frac{1+t^2}{1+t^4}\,dt.
\end{split}                                                     \tag{C6}
\]
For the first integral factor
\(1+t^4=(t^2+\sqrt2t+1)(t^2-\sqrt2t+1)\). Differentiation gives
\[
\frac{d}{dt}\log\frac{t^2+\sqrt2t+1}{t^2-\sqrt2t+1}
=\frac{2\sqrt2(1-t^2)}{1+t^4}.
\]
Both factors are positive on \([0,1]\). At 1 their ratio is
\((2+\sqrt2)/(2-\sqrt2)=(1+\sqrt2)^2\), and at 0 it is 1.
For the second integral, on \(0\le t<1\),
\[
\frac{d}{dt}\arctan\frac{\sqrt2t}{1-t^2}
=\frac{\sqrt2(1+t^2)}{1+t^4}.
\]
Its angle increases from 0 to \(\pi/2\) as \(t\) tends to 1.
Consequently
\[
\boxed{\ L(1,\chi_+)=\frac{\log(1+\sqrt2)}{\sqrt2},\qquad
L(1,\chi_-)=\frac{\pi}{2\sqrt2}\ }.                             \tag{C7}
\]
The first value involves the real unit \(1+\sqrt2\), of norm
\(-1\); the second is an angular value. Both are positive. Their
centering constants are separately fixed by
\[
c_\pm=\frac{L_\pm'}{L_\pm}(1)-\gamma_{\rm Euler}-1,\qquad
R_\pm(z)=B_\pm(z)-\log z-c_\pm.                                \tag{C8}
\]
A common conductor does not identify these constants. Nor do the
closed forms (C7) establish a prime-remainder estimate.

\subsection{C.5 A common weight profile isolates the character change}

Take the abstract label group
\(\Phi=(\mathbb Z/8\mathbb Z)^\times\) and the \emph{same} weights
for both kernels:
\[
\begin{gathered}
\eta(\tau)=\chi_+(\tau),\qquad
\kappa(\tau)=7-5\eta(\tau),\\
\kappa(1)=\kappa(7)=2,\qquad\kappa(3)=\kappa(5)=12,\\
a=60,\quad b=12,\quad x=5,\quad x_1=30,\qquad
\Phi_a=\{1,7\},\quad\Phi_b=\{3,5\}.
\end{gathered}
\]
Define the finite kernels by
\[
\begin{gathered}
u(-n)=\begin{cases}-n\pmod8,&n\text{ odd},\\1,&n\text{ even},\end{cases}\\
S_\pm(Y,\tau)=\sum_{n\le60}\lambda_\pm(n)
 \left(\frac Yn-\kappa(u(-n)\tau)\right)_+,
\qquad0\le Y\le60.
\end{gathered}                                                   \tag{C9}
\]
At \(Y=12\), starting label 3, only \(n<6\) can contribute. The
complete list of candidates with nonzero weight for at least one
character is
\[
\begin{array}{c|c|c|c|cc}
n&u(-n)3&\kappa(u(-n)3)&(12/n-\kappa)_+
 &\lambda_+(n)\text{ times ramp}&\lambda_-(n)\text{ times ramp}\\ \hline
2&3&12&0&0&0\\
3&7&2&2&4\log3&0\\
4&3&12&0&0&0\\
5&1&2&2/5&(4/5)\log5&(4/5)\log5
\end{array}.
\]
In particular,
\[
\boxed{\ S_+(12,3)=4\log3+\frac45\log5,\qquad
S_-(12,3)=\frac45\log5\ }.                                     \tag{C10}
\]
For each sign the value at starting label 5 is the same, since it
has the same weight character. The own-budget values at labels 1
and 7 are zero. Here the prime character changes the coefficient
at 3 while every label threshold remains fixed.

These four labels are an arithmetic model. Both \(K_\pm\) are
subfields of \(\mathbb Q(\zeta_8)\), with
\([\mathbb Q(\zeta_8):K_\pm]=2\), so the
four units cannot label four extensions of one fixed embedding of
either quadratic field. Also the prime 2 ramifies and uses the
specified fallback. Thus (C9) does not claim source admissibility.

\subsection{C.6 The two cutoffs and the common ramified contribution}

For \(r\in\{1,3,5,7\}\), put
\[
B_{\pm;r}(z)=\sum_{\substack{n\le z\\n\equiv r\ (8)}}
 \lambda_\pm(n)\left(\frac1n-\frac1z\right),\qquad
C_2(z)=\log2\sum_{2^e\le z}\left(\frac1{2^e}-\frac1z\right).
\]
Define these finite sums for \(z>0\), with empty sums zero. For
\(0<Y\le60\), the even label character \(\eta=\chi_+\) gives
\[
\begin{split}
S_\pm(Y,1)=S_\pm(Y,7)
=Y\bigl(&B_{\pm;3}(Y/12)+B_{\pm;5}(Y/12)\\
        &+B_{\pm;1}(Y/2)+B_{\pm;7}(Y/2)+C_2(Y/2)\bigr),\\
S_\pm(Y,3)=S_\pm(Y,5)
=Y\bigl(&B_{\pm;3}(Y/2)+B_{\pm;5}(Y/2)\\
        &+B_{\pm;1}(Y/12)+B_{\pm;7}(Y/12)+C_2(Y/12)\bigr).
\end{split}                                                     \tag{C11}
\]
This follows by partitioning odd integers by residue and treating
powers of 2 separately. At a low-weight starting label, classes 3
and 5 see threshold 12 and classes 1 and 7 see threshold 2; at a
high-weight label these thresholds reverse. At \(Y=60\) the two
cutoffs are therefore 5 and 30.

For starting label 1, every nonzero contribution in at least one
of the two kernels appears below:
\[
\begin{array}{c|c|cc}
n&(60/n-\kappa(u(-n)))_+&\text{contribution to }S_+&\text{contribution to }S_-\\ \hline
2&28&28\log2&28\log2\\
3&8&16\log3&0\\
4&13&13\log2&13\log2\\
7&46/7&0&(92/7)\log7\\
8&11/2&(11/2)\log2&(11/2)\log2\\
16&7/4&(7/4)\log2&(7/4)\log2\\
23&14/23&0&(28/23)\log23
\end{array}.
\]
At 5 the ramp is zero, even though both prime-power weights are
nonzero. Summing the table gives
\[
\begin{split}
S_+(60,1)&=\frac{193}{4}\log2+16\log3,\\
S_-(60,1)&=\frac{193}{4}\log2+\frac{92}{7}\log7
                              +\frac{28}{23}\log23.
\end{split}                                                     \tag{C12}
\]
The shared ramified coefficient can also be read from
\[
C_2(30)=\left(\frac12+\frac14+\frac18+\frac1{16}-\frac4{30}\right)\log2
       =\frac{193}{240}\log2,
\qquad C_2(5)=\frac7{20}\log2.
\]
Thus \(60C_2(30)=(193/4)\log2\) in (C12), while the
ramified part of each high-label value \(S_\pm(60,3)\) is
\(60C_2(5)=21\log2\). The residue-dependent inert contributions
remain different.

\subsection{C.7 Local half-weights and two complete gain vectors}

For each sign define
\[
\begin{split}
s_{2,\pm}(Y,\tau)&=\frac12\sum_{e\ge1}
 \left(\frac{Y}{2^e}-\kappa(u(-2^e)\tau)\right)_+,\\
s_{p,\pm}(Y,\tau)&=\sum_{\substack{e\ge1\\e\ \mathrm{odd}}}
 \left(\frac{Y}{p^e}-\kappa(u(-p^e)\tau)\right)_+
 \quad(\chi_\pm(p)=-1).
\end{split}
\]
At split primes put \(s_{p,\pm}=0\). The prime-power rule (C2)
then proves
\[
S_\pm(Y,\tau)=2\sum_p s_{p,\pm}(Y,\tau)\log p.                 \tag{C13}
\]
The ramified half-weight is at the prime 2, not at the conductor 8,
and not at the exponent 3 in the discriminant. Taking \(m=k=1\),
form the prescribed gains
\[
\gamma_{p,\pm}=\sum_{\tau\in\{1,7\}}s_{p,\pm}(60,\tau)
             +\sum_{\tau\in\Phi}s_{p,\pm}(\kappa(\tau),\tau),
\qquad \mathcal G_\pm=\sum_p\gamma_{p,\pm}\log p.
\]
All nonzero coefficients are displayed here:
\[
\begin{array}{c|rrrrr}
p&2&3&5&7&23\\ \hline
\gamma_{p,+}&193/4&20&4/5&0&0\\
\gamma_{p,-}&193/4&0&4/5&92/7&28/23
\end{array}.                                                     \tag{C14}
\]
For instance \(s_{2,\pm}(60,1)=193/8\), and all own-budget
ramified terms vanish, so the two low-weight labels give
\(\gamma_{2,\pm}=193/4\). Combining (C10)--(C14),
\[
\begin{split}
2\mathcal G_+&=2S_+(60,1)+2S_+(12,3)
 =\frac{193}{2}\log2+40\log3+\frac85\log5,\\
2\mathcal G_-&=2S_-(60,1)+2S_-(12,3)\\
 &=\frac{193}{2}\log2+\frac85\log5
   +\frac{184}{7}\log7+\frac{56}{23}\log23.
\end{split}                                                     \tag{C15}
\]
These identities check the entire finite gain accounting for both
characters, without changing the order budgets or place weights.

\subsection{C.8 Parity acts on the partner as well as on the character}

Every unit modulo 8 has square 1. Thus the unit group and its
character group are both \(C_2\times C_2\); all characters are
real and have order at most two. This contrasts with the cyclic
group modulo 5 and its quartic characters. The full table (C1)
gives the individual class projectors
\[
\mathbf1_{n\equiv r\ (8)}=\frac14\left(
 \chi_0(n)+\chi_4(r)\chi_4(n)
 +\chi_+(r)\chi_+(n)+\chi_-(r)\chi_-(n)\right),
\quad r\in\Phi.                                                \tag{C16}
\]

There is a second role for parity in the kernel itself. If we
changed the weight profile to
\(\widehat\kappa(\tau)=7-5\chi_-(\tau)\), then at every odd
prime power of nonzero \(\lambda_-\)-weight,
\[
\chi_-(-n)=\chi_-(-1)\chi_-(n)=(-1)(-1)=1.
\]
Its partner would have the \emph{same} threshold as the starting
label. The even fallback also preserves it. Therefore the kernel
\(\widehat S_-\) defined using this alternative profile satisfies
\[
\widehat S_-(\widehat\kappa(\tau),\tau)=0\qquad(\tau\in\Phi).    \tag{C17}
\]
Indeed every term has ramp
\((\widehat\kappa(\tau)/n-\widehat\kappa(\tau))_+=0\).
This explains why the common \emph{even} label character was kept
fixed in (C9): choosing the prime character itself as the weight
character for each sign would change two parts of the example at once.

\clearpage
\subsection{C.9 An explicit CM endomorphism for the negative discriminant}

For \(K_-\), a concrete elliptic model is
\[
E:\ y^2=x^3+4x^2+2x,\qquad j(E)=8000.
\]
Put \(u=\sqrt{-2}\). The degree-two endomorphism
\[
\alpha(x,y)=\left(u^{-2}\left(x+4+\frac2x\right),
                 u^{-3}y\left(1-\frac2{x^2}\right)\right)       \tag{C18}
\]
is recorded in {[}11{]}. Its formula factors through the two-isogeny
\[
(x,y)\longmapsto\left(x+4+\frac2x,\ y\left(1-\frac2{x^2}\right)\right)
\]
onto \(E':Y^2=X^3-8X^2+8X\), followed by the inverse of the
isomorphism \((x,y)\mapsto(u^2x,u^3y)\) from \(E\) to \(E'\).
Substitution checks the equations. For \(\omega=dx/y\),
\[
\alpha^*\omega=u\omega,\qquad(\alpha^2)^*\omega=-2\omega.
\]
Endomorphisms act faithfully on differentials in characteristic zero,
so \(\alpha^2=[-2]\). This exhibits the CM action of
\(\mathbb Z[\sqrt{-2}]\), while \(1+\sqrt2\) in (C7) belongs to
the real field \(K_+\). The degree-two Hasse--Weil \(L\)-function
of \(E\) remains distinct from the degree-one Dirichlet function
\(L_-(s)\).

Having a CM field does not itself produce the source's admissible
theta datum. In particular, its odd-prime period normalization in
Section 1.7 is not asserted here for discriminant \(-8\), and the
finite ramified half-weight does not prove a local theta estimate
at 2. The two characters are legitimate Dirichlet targets; the
source's auxiliary character, simultaneous construction and analytic
zero-exclusion inputs retain their separate roles.

\clearpage
\section{Use of AI-based tools}\label{use-of-ai-based-tools}

OpenAI ChatGPT was used extensively in mathematical exploration, the
construction of examples and checking programs, and drafting and editing
this exposition. The supplied reconstruction and explanatory sources
were consulted as identified above. An AI-based audit using Anthropic
Claude was supplied by the author; its mathematical and expository
comments were evaluated during revision. The accompanying programs check
the stated elementary calculations; they do not certify the full source
proof. Responsibility for the submitted text and its claims rests with
the human author.

\small

\section{References}\label{references}

\begin{enumerate}
\def\labelenumi{\arabic{enumi}.}
\item
  Jimmie Adriazola, \emph{The Alpöge--Claude Argument for the Riemann
  Hypothesis}, 26 November 2026, 117
  pp.~\href{https://github.com/jimjamzola/RH-Alpoge-Reconstruction/blob/main/canonical/main.pdf}{Public
  reconstruction repository, canonical manuscript}. The edition cited is
  identified by its date, page count and supplementary source hash; the
  repository may subsequently change.
\item
  Michael O. Rubinstein, \emph{An outline of the shortened proof of the
  Riemann hypothesis}, version 1.5.7, 29 November 2026, 49
  pp.~\href{https://www.math.uwaterloo.ca/~mrubinst/alpoge_claude_grh/rh-outline.pdf}{Author's
  PDF}.
\item
  Tokuhiro Eto, \emph{The Shortened Lean Proof of the Riemann
  Hypothesis: An Introduction for Non-specialists}, 1 December 2026, 25
  pp., Hexagon 2612.00107v1.
  \href{https://hexagonmath.org/pdf/2612.00107v1}{Versioned preprint}.
\item
  Readable grh Lean source, revision
  \path{72fead102f663d5c7a407964a13dc0cf9d977207}.
  \href{https://github.com/lsernau/grh-lean/tree/72fead102f663d5c7a407964a13dc0cf9d977207}{Pinned
  source tree}. Relevant files: \path{ArchimedeanSize.lean},
  \path{ShortAndEnough.lean}, \path{MainInequality.lean} and
  \path{OneSidedBound.lean}; paths and declaration names are listed in
  the supplementary source register.
\item
  S. A. Stepanov, ``On the number of points of a hyperelliptic curve
  over a finite prime field,'' \emph{Mathematics of the USSR-Izvestiya}
  \textbf{3} (1969), no. 5, 1103--1114.
  \href{https://doi.org/10.1070/IM1969v003n05ABEH000834}{DOI:
  10.1070/IM1969v003n05ABEH000834}.
\item
  The LMFDB Collaboration, \emph{The L-functions and Modular Forms Database},
  Dirichlet character 4.3 and elliptic curve 32.a3.
  \url{https://www.lmfdb.org/Character/Dirichlet/4/3} and
  \url{https://www.lmfdb.org/EllipticCurve/Q/32/a/3},
  consulted 2 December 2026.
\item
  NIST Digital Library of Mathematical Functions, Sections 27.8
  (Dirichlet characters) and 25.15 (Dirichlet \(L\)-functions), especially
  equations 25.15.1--25.15.2.
  \url{https://dlmf.nist.gov/27.8} and
  \url{https://dlmf.nist.gov/25.15}, consulted 2 December 2026.
\item
  The LMFDB Collaboration, \emph{The L-functions and Modular Forms Database},
  Dirichlet characters 5.4, 5.2 and 20.19, and number field 2.2.5.1.
  \url{https://www.lmfdb.org/Character/Dirichlet/5/4},
  \url{https://www.lmfdb.org/Character/Dirichlet/5/2},
  \url{https://www.lmfdb.org/Character/Dirichlet/20/19} and
  \url{https://www.lmfdb.org/NumberField/2.2.5.1},
  consulted 2 December 2026.
\item
  C. McMullen, \emph{Complex Analysis on Riemann Surfaces},
  Math 213b, Harvard University, Section 14, especially Theorem 14.3,
  printed pp. 119--120.
  \url{https://people.math.harvard.edu/~ctm/home/text/class/harvard/213b/19/html/home/course/course.pdf},
  consulted 2 December 2026.
\item
  The LMFDB Collaboration, \emph{The L-functions and Modular Forms Database},
  Dirichlet characters 8.5 and 8.3, and number fields 2.2.8.1 and 2.0.8.1.
  \url{https://www.lmfdb.org/Character/Dirichlet/8/5},
  \url{https://www.lmfdb.org/Character/Dirichlet/8/3},
  \url{https://www.lmfdb.org/NumberField/2.2.8.1} and
  \url{https://www.lmfdb.org/NumberField/2.0.8.1},
  consulted 2 December 2026.
\item
  G. Bisson, \emph{Constructing irreducible polynomials using isogenies},
  COUNT Conference, Luminy, 1 March 2023, Proposition 4.1(ii)
  (attributed there to Silverman, 1994).
  \url{https://gaati.org/bisson/res/count23.pdf},
  consulted 2 December 2026.
\end{enumerate}

\end{document}